\documentclass[11pt]{article}
\usepackage[left=2.5cm, right=2.5cm,top=2cm,bottom=2cm]{geometry}

\usepackage[utf8]{inputenc} 
\usepackage[T1]{fontenc}    
\usepackage{hyperref}       
\usepackage{url}            
\usepackage{booktabs}       
\usepackage{nicefrac}       
\usepackage{microtype}      
\usepackage{amsmath,amssymb,amsfonts,amsthm,mathtools}
\usepackage{todonotes, hyperref}
\usepackage{graphicx}
\usepackage[ruled,vlined,linesnumbered]{algorithm2e}
\let\oldnl\nl
\newcommand{\nlnonumber}{\renewcommand{\nl}{\let\nl\oldnl}}
\usepackage{subcaption}
\usepackage[numbers]{natbib} 

\usepackage[normalem]{ulem}
\usepackage{array}

\newcommand{\norm}[1]{\left\lVert \smash{#1} \right\rVert}
\renewcommand{\d}{\, \mathrm{d}}
\newcommand{\e}{\mathrm{e}}

\newcommand{\R}{\mathbb{R}}
\newcommand{\N}{\mathbb{N}}

\newcommand{\F}{\mathcal{F}}
\newcommand{\C}{\mathbb{C}}

\newcommand{\X}{\mathcal{X}}
\newcommand{\bm}{\boldsymbol}
\newcommand{\mc}{\mathcal}
\renewcommand{\epsilon}{\varepsilon}
\newcommand{\eps}{\epsilon}

\usepackage{pgfplots}

\newcommand{\x}{\bm{x}}

\DeclareMathOperator{\supp}{supp}
\DeclareMathOperator{\argmax}{argmax}
\newtheorem{theorem}{Theorem}[section]
\newtheorem{lemma}[theorem]{Lemma}
\newtheorem{corollary}[theorem]{Corollary}

\theoremstyle{definition}
\newtheorem{definition}[theorem]{Definition}

\newtheorem{remark}[theorem]{Remark}
\numberwithin{equation}{section}
\numberwithin{table}{section}

\newcommand{\keywords}[1]{\par\medskip\noindent\textbf{Keywords:} #1}

\title{Computing Exact Best $s$-Term Approximations in
High Dimensions}

\author{%
  Ben Adcock\thanks{Simon Fraser University, Burnaby, Canada (ben\_adcock@sfu.ca, laura\_weidensager@sfu.ca)}
  \and
  Simone Brugiapaglia\thanks{Concordia University, Montr\'eal, Canada (simone.brugiapaglia@concordia.ca)}
  \and
  Laura Weidensager\footnotemark[1]
    }

\begin{document}
\maketitle

\begin{abstract}
Best $s$-term approximation is a key concept in the approximation of high-dimensional functions, especially when using sparse polynomial approximation techniques. However, the best $s$-term approximation itself is rarely computed, since, in general, it involves computing and sorting infinitely-many coefficients of the target function. We show that for functions with structured polynomial
  coefficients, namely separable functions, ridge functions and sums of a few such functions, the exact best
  $s$-term approximation can be computed efficiently even in high or infinite dimensions. We introduce an algorithm titled dimension-iterative search (DIS) that constructs the set of all
  coefficients above a threshold $\varepsilon$ variable by variable. For separable functions, its cost is bounded by $4d^*S(\eps)+1$ operations, where $S(\varepsilon)\geq s$ is the size of the computed index set and $d^*$ is the number of active variables, independently of the dimension $d$. DIS is efficient, allowing, for example, the computation of best $s$-term approximations in several hundred dimensions and large values of $s$ (up to tens of thousands) in a matter of seconds. We also give conditions under which the DIS algorithm can compute best $s$-term approximations to functions of infinitely many variables. Having introduced DIS, we then apply it to numerically study best $s$-term approximation rates for several important classes of high- and infinite-dimensional functions. For
  holomorphic functions and the Legendre basis, we showcase the transition from exponential decay in
  low dimensions to dimension-independent algebraic decay. For ridge functions and Hermite polynomials, we demonstrate a similar transition from algebraic decay for finite $d$ to subalgebraic decay for $d=\infty$.
\end{abstract}


\section{Introduction}
Many problems in computational science and engineering -- in particular, in uncertainty quantification, parametric PDEs and operator learning -- require the approximation of
functions of many, or even countably many, variables with high accuracy, see~\cite{CoDe15, AdBrWe17}.
This task can be daunting or potentially impossible. Fortunately, in many scientific and engineering applications, the target function, despite being high-dimensional, is a smooth function. Such smoothness allows the use of polynomial approximation schemes, see~\cite{CoDeSc10, Sullivan2015, Smith2024}.

A widely used approach expands a function in a
tensor-product orthonormal basis and retains only a small number $s$ of these terms. The optimal choice leads to the best $s$-term approximation, a central concept of nonlinear approximation \cite{DeVore98,Te11}. Its error
$\sigma_s(f)$ is the natural benchmark for any sparse approximation method: it is a lower bound for the error of every approximation with $s$ terms, and its decay in $s$ quantifies how compressible a function is in the given basis. These methods include for example sparse grids and adaptive interpolation
\cite{GeGr03,ChCoSc14}, least squares \cite{CoMi17}, compressed sensing
\cite{RaWa16,ChDeTrWe16,AdBrWe17} and deep neural networks \cite{OpSc21,AdBrDeMo24}.

\paragraph{The gap between theory and computation.} 
Despite its central role, the best $s$-term approximation itself is rarely computed. Computing it requires selecting the $s$ largest coefficients among infinitely many. Naive approaches first enumerate a large candidate set, such as a total degree or hyperbolic cross index set, compute all the coefficients within this set and then identify the $s$ largest. Unfortunately, this quickly becomes prohibitively expensive as the dimension increases, due to the rapid growth of the candidate set. To illustrate, in Table~\ref{tab:dis_vs_naive} we calculate the size of total degree index set ($\text{TD}(n) = \{\bm n \in \N_0^d \colon  \norm{\bm n}_1 \leq  n\}$) and hyperbolic cross index set ($\text{HC}(n) = \{\bm n \in \N_0^d \colon \prod_{i=1}^d (1 + n_i) \leq n\} $) that contain the best $s$-term index set of the test function~\eqref{eq:f_1}. Already the total degree set of degree $12$ in $d=64$ dimensions contains about $10^{13}$ indices. 
In practice, best $s$-term index sets are therefore replaced by quasi-optimal sets constructed from a priori bounds on the coefficients~\cite{BeNoTaTe14,NoTaTe16}, or by adaptively constructed sets
\cite{GeGr03, ChCoSc14}. As a consequence, two questions usually remain open in numerical studies. First, how close is a given method to the best $s$-term approximation? Second, how well do the theoretical rates, which are asymptotic and involve unknown or very large constants, describe the error for values of sparsity that are relevant in practice? In addition, it is often the case that several different types of rates hold for a given class of functions (e.g., algebraic or exponential), one dominating in low dimensions, the other in higher dimensions. This raises a third question: when as $d$ increases does the transition occur?

\begin{table}[t]
  \centering
\begin{tabular}{rr|rr|rr}
$d$ & $s$ & $n_{\mathrm{TD}}$ & $|\mathrm{TD}(n)|$ & $n_{\mathrm{HC}}$ & $|\mathrm{HC}(n)|$  \\ \hline
8 & 1000 & 11 & 75582 & 48 & 11031 \\
32 & 1000 & 9 & $3.5 \cdot 10^{8}$ & 24 & $3.1 \cdot 10^{5}$ \\
64 & 10000 & 12 & $3.1 \cdot 10^{13}$ & 64 & $2.1 \cdot 10^{8}$ \\
128 & 10000 & 11 & $6.2 \cdot 10^{15}$ & 48 & $2.0 \cdot 10^{9}$ \\
256 & 10000 & 11 & $1.0 \cdot 10^{19}$ & 48 & $5.9 \cdot 10^{10}$ \\
\end{tabular}
\caption{Calculation of index sets for the naive strategy for the function~\eqref{eq:f_1}. ${\mathrm{TD}(n)}$ and
    ${\mathrm{HC}(n)}$ define the smallest total degree set and hyperbolic cross containing the best $s$-term index set.}
    \label{tab:dis_vs_naive}
\end{table}

\paragraph{This paper: an algorithm for exact best $s$-term approximation.}

 In this paper, we introduce an algorithm, dimension-iterative search (DIS), as well as several variants, to explore these questions computationally for functions with certain structured coefficients. In Algorithm~\ref{alg:DIS} we consider the following setting. 
Let $\Omega = \Omega_1 \times \cdots \times \Omega_d$ be a tensor-product domain with measure $\mu = \prod_{i=1}^d \mu_i$. Let $\{ \phi_i \}_{i \in \N_0}$ be an orthonormal basis of the one-dimensional spaces $L^2_{\mu_i}(\Omega_i)$ with $\phi_0=1$. Then, $\phi_{\bm n} = \prod_{i=1}^d\phi_{n_i}(x_i)$ is a tensor product basis for $L^2_\mu(\Omega)$. We write
$$f= \sum_{\bm n\in \N_0^d} c_{\bm n}(f)\phi_{\bm n},$$
where $c_{\bm n }(f) = \langle f, \phi_{\bm n}\rangle_{L_{\mu}^2(\Omega)}$ are the corresponding coefficients of $f$. 
 We consider functions $f$ which are separable, i.e., products of univariate functions
 $f(\bm x)=\prod_{i=1}^df_i(x_i)$.
The $d$-dimensional coefficients of such functions factor into a product of one-dimensional coefficients, i.e.,
$c_{\bm n} = \prod_{i=1}^d c_{n_i}(f_i)$. 
DIS takes advantage of this structure to calculate the best $s$-term approximation for separable functions dimension by dimension, assuming that the one-dimensional coefficients are known exactly. The exactness of DIS will be shown in Theorem~\ref{thm:DIS-correct}. DIS returns the index set $\Lambda(\varepsilon,f)$ of all coefficients above a threshold $\varepsilon$ exactly with at most $ 4d^*s+1$ operations, where $s$ is the corresponding sparsity and $d^*$ is the number of active variables.

\paragraph{Accuracy $\epsilon$ vs.\ sparsity $s$.}
The task in best $s$-term approximation is to find a set of largest $s$ coefficients (in absolute value). The related question is to find all coefficients with absolute value above some threshold $\epsilon$. Our DIS algorithm finds the latter, meaning that there is the additional task of choosing an appropriate parameter $\epsilon$ beforehand. The relation between the sparsity $s$ and the threshold $\epsilon$ is not easy and depends heavily on the function and, therefore, the decay of its coefficients. Nonetheless, in Algorithm~\ref{alg:eps} we introduce an efficient algorithm based on DIS for computing the largest $s$ coefficients for a given value of $s$.

\paragraph{From infinite to finite-dimensional functions.}
For functions of countably many variables, every computation has to work with a finite number $d$ of variables.
The effect of such a dimension truncation is usually quantified by an estimate of the truncation error in $L^2$.
Such an estimate, however, does not reveal whether the truncation changes the best $s$-term approximation itself,
i.e., whether some of the $s$ largest coefficients of the infinite-dimensional function involve variables beyond
the first $d$. For separable holomorphic functions, we close this gap. We give an explicit condition on the dimension~$d$, in
terms of the threshold $\varepsilon$ and the anisotropy parameters $\bm\rho$ of the holomorphy domain, under which all
coefficients of absolute value at least $\varepsilon$ only depend on the first $d$ variables in Theorem~\ref{thm:inf_to_finite}. 
Under this condition, applying DIS to the $d$-dimensional truncation yields the
exact index set of the infinite-dimensional function, not merely an approximation of it. In other words, DIS is capable of computing best $s$-term approximations to functions of infinitely-many variables.

\paragraph{Ridge functions.} Having studied separable functions, we then focus on a different type of structure which also allows for efficient computation.
If $f$ is a ridge function, $f(\bm x)=g(\bm a^\top\bm x)$, its Hermite coefficients factorize into a
one-dimensional coefficient of $g$ and a product over the entries of $\bm a$. The modified search
Algorithm~\ref{alg:DIS_ridge} computes the exact best $s$-term approximation from the
one-dimensional Hermite coefficients and $\bm a$, also for functions of infinitely many variables.
We complement it with error bounds and observe numerically, for algebraically decaying
coefficients of $g$, a transition from algebraic decay for finite $d$ to subalgebraic decay for
$d=\infty$.

\paragraph{Sums of separable functions.}
Many functions of interest are not separable, but can be written as a sum of a few separable
terms. Their coefficients no longer factorize, and coefficients of
different terms may cancel. In Section~\ref{sec:sums} we show that the index set
$\Lambda(\varepsilon,f)$ can nevertheless be computed exactly by applying the DIS algorithm to every term.

\paragraph{Outline of this paper.}
In Section~\ref{sec:DIS} we introduce the dimension-iterative search for separable functions, prove
that it returns the exact index set, analyze its computational cost for exponentially and
algebraically decaying coefficients in Section~\ref{sec:complexity}, and describe how the threshold $\epsilon$
is determined for a prescribed sparsity~$s$ in Section~\ref{sec:eps_s}. Section~\ref{sec:legendre}
considers holomorphic functions and Legendre polynomials: we show under which condition the index
set of a function of infinitely many variables is obtained from a finite-dimensional truncation, and
compare the computed best $s$-term errors with the known exponential and algebraic rates. In
Section~\ref{sec:hermite} we turn to Hermite polynomials and ridge functions, for which we present a
modified search algorithm, derive error estimates and present numerical experiments. Table~\ref{tab:rates} summarizes which decay of the best $s$-term error is covered by which result. Finally, Section~\ref{sec:sums} extends the approach to sums of
separable functions. A MATLAB implementation of the algorithms and the code to reproduce all numerical
experiments of this paper are available at \url{https://github.com/Laura1110/DIS-best-s-term}.

\begin{table}[t]
  \centering
  \small
  \begin{tabular}{llll}
    \toprule
    Basis & Function class & Decay of $\sigma_s(f)$ & Result \\
    \midrule
    Legendre & holomorphic, $d<\infty$ & exponential & Thm.~\ref{thm:expo_decay2} from~\cite{Ad22} \\
             & $(\bm b,\epsilon)$-holomorphic, $d\leq\infty$ & algebraic & Thm.~\ref{thm:algebraic_decay_infinite} from~\cite{Ad22} \\
    \midrule
    Hermite  & ridge, algebraic $\tilde c_n$, $d<\infty$ & algebraic, rate decreasing in $d$ & Thm.~\ref{thm:ridge-rates} \\
             & ridge, exponential $\tilde c_n$, $d\leq\infty$ & algebraic or faster & Thm.~\ref{thm:ridge-rates2} \\
             & ridge, algebraic $\tilde c_n$, $d\leq\infty$ & subalgebraic & Cor.~\ref{cor:ridge-subalg} \\
    \bottomrule
  \end{tabular}
  \caption{Bounds on the best $s$-term approximation error $\sigma_s(f)$ considered in this paper.
    $d\leq\infty$ indicates bounds that hold uniformly in $d$, including functions of infinitely many
    variables. The coefficients $\tilde c_n$ denote the one-dimensional Hermite coefficients of $g$ of a
    ridge function $f(\bm x)=g(\bm a^\top\bm x)$.}
  \label{tab:rates}
\end{table}

\section{Dimension-iterative calculation of best $s$-term approximation}\label{sec:DIS}
In this section we propose an algorithm, which calculates the exact best $s$-term approximation of separable functions $f(\x)= \prod_{i=1}^df_i(x_i)$ in a fast way.
In the following we collect some well-known definitions which we will need in this paper.
\begin{definition}
Let $0<p\leq \infty$, $\bm c\in \ell_p$ and $s\in \N$. The $\ell_p$-norm \textbf{best $s$-term approximation error} of the vector $\bm c$ is 
\[\sigma_s(\bm c)_p= \inf\left\{\norm{\bm c-\bm z}_p\mid \bm z\in \ell_p,|\supp(\bm z)|\leq s\right\}.\]
\end{definition}
Similarly, for a function the best $s$-term approximation is defined by the following.
\begin{definition}\label{def:best-s-term}
Let $\mathcal{B} = \{\phi_{\bm n}\}_{\bm n \in \mathbb{N}_0^d}$ be an orthonormal basis of $L^2_\mu(\Omega)$ and $s \in \mathbb{N}$. 
The \textbf{best $s$-term approximation error} of a function $f \in L^2_\mu(\Omega)$ with respect to $\mathcal{B}$ is defined as
\[
\sigma_s(f)_{L^2_\mu(\Omega)}= \inf \left\{ \left\| f - \sum_{\bm n \in \Lambda} c_{\bm n} \phi_{\bm n} \right\|_{L^2_\mu(\Omega)} \ \middle|\  \Lambda \subset \mathbb{N}_0^d, \ |\Lambda| \le s, \ c_{\bm n} \in \C \right\}.
\]
In the same fashion, we call an index set $\Lambda\subset\mathbb N_0^d$ with $|\Lambda|=s$ a \textbf{best $s$-term index set} $\Lambda(s,f)$ of $f$ if
\[
  |c_{\bm n}(f)|\geq|c_{\bm m}(f)|\qquad\text{for all }\bm n\in\Lambda,\ \bm m\notin\Lambda .
\]
\end{definition}
The index set $\Lambda(s,f)$ is unique unless
several coefficients have the same absolute value as the $s$-th largest one.\par

Best $s$-term approximation is a central concept of nonlinear approximation theory
\cite{DeVore98,Te11}. For functions of many or countably many variables, in particular solutions of
parametric PDEs, best $s$-term rates for Taylor, Legendre and Hermite expansions have been established under
holomorphy assumptions, see, e.g.,
\cite{CoDeSc10,CoDe15,BaCoMi17}
for the bounded case and \cite{HoSc14} for the Gaussian case. We also refer to \cite{Ad22} for a comprehensive overview. In practice, the index sets of best
$s$-term approximations are usually replaced by quasi-optimal sets constructed from a priori bounds on the
coefficients \cite{BeNoTaTe14,NoTaTe16} or by adaptive algorithms
\cite{ChCoSc14}. In contrast, the algorithms proposed in this paper compute the exact best $s$-term
approximation for separable functions, ridge functions and sums thereof, which allows us to assess the
sharpness of the theoretical rates in high dimensions.\par

Our aim here is to calculate the best $s$-term index set $\Lambda(s,f)$ from Definition~\ref{def:best-s-term}. Thereby, we assume that the one-dimensional coefficients $c_{n_i}(f_i)$ can be computed to some sufficient accuracy. This one-dimensional computation can typically be done very efficiently. We will study especially the following cases, but our algorithm is applicable to a general setting of any tensor-product basis and any decay of the one-dimensional coefficients.
\paragraph{Basis.}
The main idea of our DIS algorithm can be applied to every tensor product basis. However, we will study the following cases:
\begin{itemize}
    \item Legendre polynomials as a basis with respect to the uniform distribution on $[-1,1]^d$ in Section~\ref{sec:legendre};
    \item Hermite polynomials as a basis with respect to the Gaussian distribution on $\R^d$ in Section~\ref{sec:hermite},
\end{itemize}

\paragraph{Coefficient decay.}
 We will study the following decay rates of the one-dimensional coefficients:
\begin{itemize}
    \item Exponential decay $|c_n(f_i)|\leq C_{\alpha_i} \e^{-\alpha_i n }$ for $i =1,\ldots,d$ and $\alpha_i>0$;
    \item Polynomial decay $|c_n(f_i)|\leq C_{\alpha_i}  (1+n)^{-\alpha_i}$ for $i =1,\ldots,d$ and $\alpha_i>0$.
\end{itemize}

\subsection{The dimension-iterative search (DIS)}
We now construct an algorithm which constructs a best $s$-term index set $\Lambda(s,f)\subset \N^d_0$ from Definition~\ref{def:best-s-term}. To do so, we first design an algorithm that computes the related index sets that contain all coefficients bigger than some threshold $\epsilon$,
\begin{equation}
\label{eq:Lambda_eps}
\Lambda(\eps,f) \coloneqq \{\bm{n}\in \N^d_0 \mid |c_{\bm n}(f)|\geq \eps \}.
\end{equation}
Notice that
\begin{equation}
\label{eq:Lambda-goal}
\bm{n} \notin \Lambda \quad \Leftrightarrow \quad |c_{\bm{n}} (f)| < \epsilon.
\end{equation}
We will denote the size of this index set by
\begin{equation}\label{eq:S_eps}
S(\eps )\coloneqq |\Lambda(\eps,f)|. 
\end{equation}
Note that we also use the notation $\Lambda(s,f)$ for an index set realizing the best $s$-term approximation and overload the notation here. The specific use will be clear from context. \par
The problems of computing $\Lambda(s,f)$ and $\Lambda(\varepsilon,f)$ are related but not exactly the same. 
We will describe how to find a good threshold parameter $\eps$ given the sparsity $s$ later in Section~\ref{sec:eps_s}, i.e., how to find a good estimate for $\eps$ such that $S(\eps) \geq s$, so that one can readily obtain $\Lambda(s,f)$ from $\Lambda(\varepsilon,f)$.

\subsubsection*{The general idea of the algorithm}
The basic idea of our algorithm is to construct the index set $\Lambda(\eps,f)$ in a dimension-iterative way. We assume that there is routine available for the calculation of the one-dimensional coefficients. We start with the one-dimensional coefficients of $f_1$ and construct the one-dimensional index set $\Lambda_1 = \{n \mid |c_{n}(f_1)|\geq \eps\}$. Then, iteratively, we add entries to the vectors $\bm n$. We calculate the next index set $\Lambda_{i+1}$ by adding for every index $\bm n \in \Lambda_i$, in direction $i+1$ all indices where the absolute value of the $(i+1)$-th one-dimensional coefficient is bigger than $\eps/\theta$, where $\theta = \prod^{i}_{\ell=1} | c_{n_\ell}(f_{\ell}) |$. 
More formally, this means that
\[\Lambda_i = \{\bm n = (n_1,\ldots, n_i)\in \N^{i}\colon  \prod_{j=1}^i|c_{n_j}(f_j)|\geq \epsilon \}.\]
The procedure is summarized in Algorithm~\ref{alg:DIS}. The algorithm stops at the \textbf{effective dimension} $d^*$, which is defined by
\[d^* \coloneqq \#\big\{ i\in[d] : c_{\mathrm{sec},i}\geq\varepsilon \big\},\]
where $c_{\mathrm{sec},i}$ is the second largest absolute one-dimensional coefficients and $[d]\coloneqq \{1,\ldots, d\}$.
We give some details about the precomputation Algorithm~\ref{alg:DIS_pre} in the following.

\begin{algorithm}[tb]
\caption{Precomputation}
\label{alg:DIS_pre}
\SetKwInOut{Input}{Inputs}
\SetKwInOut{Output}{Outputs}
\Input{tolerance $\epsilon > 0$, algorithm for calculating the coefficients $c_n(f_i)$ of one-dimensional functions}
\Output{scaled $c_n(f_i)$, constants $c_{\text{sec},i}$, active dimensions $d^*$, 1D candidate sets $\mc K_i(\eps)$, ordering of the dimensions}
\BlankLine
Calculate the one-dimensional coefficients $c_n(f_i)$ for the index set $\{n\mid |c_n(f_i)|\geq \eps\}$ for all $i\in [d]$\\
Calculate $c_{\max,i} = \max_{n} |c_n(f_i)|$ \\
Update tolerance: $\epsilon \leftarrow \frac{\epsilon}{\prod_{i=1}^d c_{\max,i}} $ \\
Scale coefficients: $c_{n}(f_i) \leftarrow \frac{c_{n}(f_i)}{c_{\max,i}}$ for all $i\in [d]$ \\
Calculate second largest absolute coefficient: \[c_{\text{sec},i} = \min_{i} \max_{n}\{ |c_n(f_i)|\mid n\neq \argmax|c_n(f_i)|\} \text{ for all } i\in [d].\] \\
Calculate active dimensions: $d^*=\# \{i\in [d]\mid c_{\text{sec},i} \geq \epsilon\}$  \label{line:d_min}\\
Reorder the dimensions $\{1,\ldots, d^*\}$ by increasing $c_{\text{sec},i}$\label{line:sort_dims}\\
Define 1D candidate sets: $\mathcal{K}_i(\eps) = \{n\mid |c_n(f_i)|\geq \epsilon\}$ for all $i\in [d]$ and sort them

\end{algorithm}

\subsubsection*{The precomputation}
As a precomputation step in Algorithm~\ref{alg:DIS_pre} we scale the one-dimensional coefficients such that the largest absolute value equals $1$ for all $i\in [d]$ by
\begin{align}
    c_{\max,i} &\coloneqq \max_{n} |c_n(f_i)|,  \quad   c_{n}(f_i) \leftarrow \frac{c_{n}(f_i)}{c_{\max,i}}.\label{eq:rescaling}
\end{align}
With this scaling, condition~\eqref{eq:Lambda-goal} for the desired index set $\Lambda = \Lambda(\eps,f)$ is equivalent to
\begin{equation}
\label{eq:Lambda-goal_scaled}
\bm{n} \notin  \Lambda \quad \Leftrightarrow \quad | c_{\bm{n}} (f)| < \frac{\epsilon}{\prod_{i=1}^d c_{\max,i}} .
\end{equation}
and the index sets $\Lambda_i$ are non-decreasing, i.e.,
\[|\Lambda_1| \leq \ldots \leq |\Lambda_d|.\]
Additionally, we calculate the second largest absolute coefficients, reorder the dimensions like described in~Algorithm~\ref{alg:DIS_pre} and define the one-dimensional candidate sets $\mathcal{K}_i(\eps) = \{n\mid |c_n(f_i)|\geq \epsilon\}$.

\begin{algorithm}[tb]
\caption{DIS algorithm for separable functions}
\label{alg:DIS}
\SetKwInOut{Input}{Inputs}
\SetKwInOut{Output}{Outputs}
\Input{tolerance $\epsilon > 0$, scaled coefficients $c_n(f_i)$, constants $c_{\text{sec},i}$, active dimensions $d^*$, 1D candidate sets $\mc K_i(\eps)$, ordering of the dimensions provided by Algorithm~\ref{alg:DIS_pre}}
\Output{Index set $\Lambda$ satisfying \eqref{eq:Lambda-goal}}
\BlankLine
\nlnonumber
\textbf{Iterative calculation of index set $\Lambda$:} \\
Set $\Lambda_1 = \mathcal{K}_1(\eps)$
\\
\For{$i = 1,\ldots ,d^*-1$}{
Set $\Lambda_{i+1} = \emptyset$
\\
\For{$\bm{n} = (n_1,\ldots,n_i) \in \Lambda_i$}{
Compute $\theta = \prod^{i}_{\ell=1} | c_{n_\ell}(f_{\ell}) |$\label{line:theta}
\\
Compute $\mathcal K_{i+1}( \epsilon / \theta )$ \label{line:K}
\\
Update $\Lambda_{i+1}  = \Lambda_{i+1} \cup \{ (\bm{n},n_{i+1}) : n_{i+1} \in \mathcal K_{i+1}( \epsilon / \theta ) \}$\label{line:update}
}
}
Set $\Lambda = \{(\bm n,\bm 0)\mid \bm n\in \Lambda_{d^*}\}$
\end{algorithm}

\subsubsection*{Ordering of the dimensions}
The output of Algorithm~\ref{alg:DIS} does not depend on the order in which the active dimensions are
processed, but its cost does. Once the last non-zero entry of an index $\bm n\in\Lambda(\varepsilon,f)$ has
been assigned, the corresponding partial index belongs to all subsequent sets $\Lambda_j$ and is therefore
carried along in every remaining iteration. The cost is thus smallest if dimensions that are non-zero in
many indices are processed last. Since every index with $n_i\neq0$ contains a factor of at most
$c_{\mathrm{sec},i}$, the second largest coefficient indicates how often dimension $i$ is non-zero.
Algorithm~\ref{alg:DIS_pre} therefore sorts the dimensions by increasing $c_{\mathrm{sec},i}$
(Line~\ref{line:sort_dims}), so that they are processed from the weakest to the strongest. For algebraically
decaying coefficients, this prevents the first set $\Lambda_1$ from already being of the order of
$S(\varepsilon)$. Other orderings are conceivable; we use this one because it is simple, costs only
$\mathcal O(d\log d)$ operations and, being independent of $\varepsilon$, has to be computed only once.

\subsubsection*{Analysis of the algorithm}
In the following theorem we show that Algorithm~\ref{alg:DIS}, together with the precomputation in Algorithm~\ref{alg:DIS_pre}, finds an exact best $s$-term approximation.
\begin{theorem}\label{thm:DIS-correct}
Let $\eps>0$ and $f=\prod_{i=1}^df_i$ be a separable function with given exact one-dimensional coefficients. First, apply the precomputation Algorithm~\ref{alg:DIS_pre}, then Algorithm~\ref{alg:DIS}, applied to the output of this precomputation, calculates a best $s$-term index set 
$\Lambda(\eps,f)$ of the function $f$ satisfying \eqref{eq:Lambda_eps}. 
\end{theorem}
\begin{proof}
Let $c_{\bm{n}}(f) = \prod_{i=1}^d c_{n_i}(f_i)$ be the scaled coefficients of the separable function.
Due to the rescaling step in Algorithm~\ref{alg:DIS_pre}, we have $\max_{n} |c_{n}(f_i)| = 1$ for all one-dimensional coefficients.
Let $\epsilon > 0$ be the updated tolerance by Algorithm~\ref{alg:DIS_pre} and let $\theta_k(\bm{n}) \coloneqq \prod_{i=1}^k |c_{n_i}(f_i)|$ denote the partial product of the absolute values of the coefficients up to dimension $k$.
Since $|c_n(f_i)| \le 1$, the sequence $(\theta_k(\bm{n}))_{k=1}^d$ is monotonically decreasing, which implies $\theta_d(\bm{n}) \le \theta_k(\bm{n})$ for all $1 \le k \le d$. In the following we show that the output $\Lambda$ of the algorithm is the same as the best $s$-term approximation set $\Lambda(\eps,f)$.\par

$\Lambda \supseteq \Lambda(\eps,f)$:\\
Let $\bm{n} \in \mathbb{N}^d$ be a multi-index satisfying $|c_{\bm{n}}(f)| = \theta_d(\bm{n}) \ge \epsilon$.
Due to its monotonicity, $\theta_k(\bm{n}) \ge \epsilon$ must hold for all $k \le d$.
Consequently, in iteration step $i$, the index $n_{i+1}$ satisfies the condition $|c_{n_{i+1}}(f_{i+1})| \ge\epsilon / \theta_{i}(\bm{n})$ and is thus included in the candidate set $\mathcal K_{i+1}( \epsilon / \theta )$.
For dimensions $j > d^*$, by construction of $d^*$, it holds that $\max_{n \neq 0} |c_n(f_j)| < \epsilon$.
If $n_j \neq 0$ for some $j \ge d^*$, it would follow that $\theta_j(\bm{n}) = \theta_{j-1}(\bm{n}) \cdot |c_{n_j}(f_j)| \le 1 \cdot |c_{n_j}(f_j)| < \epsilon$, which contradicts $\theta_d(\bm{n}) \ge\epsilon$.
Therefore, we must have $n_j = 0$ for all $j \ge d^*$. \par
$\Lambda \subseteq \Lambda(\eps,f)$:\\
Every multi-index $\bm{n} \in \Lambda$ is constructed such that $|c_{n_i}(f_i)| \ge \epsilon / \theta_{i-1}(\bm{n})$ holds for the active dimensions, which inductively yields $\theta_i(\bm{n}) \ge \epsilon$.
Since $c_0(f_j) = 1$ for all dimensions after termination (due to the scaling), the final product does not change anymore, yielding $|c_{\bm{n}}(f)| = \theta_d(\bm{n}) \ge \epsilon$.
\end{proof}

\subsubsection*{Related Literature}
For index sets of the form $\{\bm n\colon \bm\mu^{\bm n}\geq\epsilon\}$ with a non-increasing sequence
$\bm\mu$, the authors of~\cite[Section~4]{BiAnSc09} give a recursive enumeration over
the variables, as well as the asymptotic cardinality of these sets for algebraically decaying
$\bm\mu$. Algorithm~\ref{alg:DIS} is based on the same decomposition along the variables, but
operates on the actual one-dimensional coefficients, which need neither be monotone nor of geometric
type.\par
A closely related approach is the dimension-incremental algorithm~\cite{KaPoTa23}, which also constructs an index set component by component, in bounded orthonormal product bases. Their method addresses a different problem: the function is only accessible through point evaluations and approximates projected coefficients from samples by cubature rules. 
The algorithm does not compute the best $s$-term approximation. Its guarantee states that, with high probability and under assumptions on the cubature rules and on an a~priori search space, the output contains all indices whose coefficients exceed a given threshold. The output may contain further indices, and the coefficients are only approximated.
The two approaches lead to different strategies for ordering the dimensions: whereas \cite{KaPoTa23} start with the dimension whose projected index set is largest in order to keep later candidate sets small, the cost of our
algorithm is minimized by processing the weakest dimensions first.

\subsection{Computational complexity}\label{sec:complexity}
For the computational cost of Algorithm~\ref{alg:DIS} we have the following result.
\begin{theorem}\label{thm:DIS-cost}
Excluding the precomputation in
  Algorithm~\ref{alg:DIS_pre}, the DIS Algorithm~\ref{alg:DIS} requires at most 
      \[
   4\sum_{i=1}^{d^*}|\Lambda_i|+1\;\leq\;4\,d^*S(\epsilon)+1
      \]
      floating-point operations. Moreover, in addition
  to the precomputed one-dimensional coefficients, at most $2S(\varepsilon)$
  floating-point numbers have to be stored at any time. 
\end{theorem}
\begin{proof}
Throughout, the indices are stored on the active dimensions only, the inactive dimensions are implicitly
  zero. \\
  \emph{Floating-point operations.} Since the one-dimensional coefficients are sorted in
  Algorithm~\ref{alg:DIS_pre}, the set $\mathcal K_1(\varepsilon)$ is found by at most $|\Lambda_1|+1$ comparisons. Now fix $i\in[d^*-1]$ and $\bm n\in\Lambda_i$. Computing the threshold $\varepsilon/\theta_i(\bm n)$ requires one division. Since the coefficients of dimension $i+1$ are sorted and the first one equals $1\geq\varepsilon/\theta_i(\bm n)$, the set $\mathcal K_{i+1}(\varepsilon/\theta_i(\bm n))$ is a non-empty prefix of the sorted list, which is found by at most
  $|\mathcal K_{i+1}(\varepsilon/\theta_i(\bm n))|+1$ comparisons. Each of its elements yields one element
  $(\bm n,n_{i+1})$ of $\Lambda_{i+1}$, whose value $\theta_{i+1}=\theta_i(\bm n)\,|c_{n_{i+1}}(f_{i+1})|$ requires one
  multiplication, since $\theta_i(\bm n)$ is stored together with $\bm n$. As every element of $\Lambda_{i+1}$ has
  exactly one parent in $\Lambda_i$, we have
  $\sum_{\bm n\in\Lambda_i}|\mathcal K_{i+1}(\varepsilon/\theta_i(\bm n))|=|\Lambda_{i+1}|$. Hence iteration $i$
  requires at most $2|\Lambda_i|+2|\Lambda_{i+1}|$ floating-point operations. Summing over $i$ and adding the
  cost of $\Lambda_1$ gives at most
  \[
    |\Lambda_1|+1+\sum_{i=1}^{d^*-1}\big(2|\Lambda_i|+2|\Lambda_{i+1}|\big)\leq4\sum_{i=1}^{d^*}|\Lambda_i|+1,
  \]
where $|\Lambda_i|\leq S(\varepsilon)$ yields the second bound.\\
\emph{Memory.} Iteration $i$ only accesses $\Lambda_i$ and $\Lambda_{i+1}$, so that $\Lambda_{i-1}$ can be
  discarded once $\Lambda_{i+1}$ has been constructed. Every element of $\Lambda_i$ is stored as $i$ integers
  together with one floating-point value $\theta_i$. Hence, at most
  $|\Lambda_i|+|\Lambda_{i+1}|\leq2S(\varepsilon)$ floating-point numbers are stored at any time.
\end{proof}

The previous theorem states a bound for the computational costs in terms of $S(\epsilon)$. If the decay of the one-dimensional coefficients is known, we state bounds for these costs in terms of $\epsilon$ in the following. We assume that the one-dimensional coefficients are already scaled using Algorithm~\ref{alg:DIS_pre}.
 
\subsubsection*{Exponential decay.}
Assume that
\begin{equation}\label{eq:exp-decay}
  |c_n(f_i)| \leq \e^{-\alpha_i n}, \qquad n\in\mathbb{N}_0,\; i\in[d^*],
\end{equation}
and let $0<\alpha_{1}\leq\alpha_{2}\leq\dots\leq\alpha_{d^*}$ denote the parameters of the active dimensions in increasing order.
 Then $\Lambda(\varepsilon,f)$, restricted to the active dimensions, is contained in the
anisotropic total degree set
\[
  \Lambda^{\mathrm{TD}}(\varepsilon)\coloneqq\Big\{\bm n\in\N_0^{d^*}:\sum_{k=1}^{d^*}\alpha_{k}n_k\leq\ln(1/\varepsilon)\Big\},
\]
with equality if \eqref{eq:exp-decay} holds with equality. Since a dimension $i$ can only be active if
$\e^{-\alpha_i}\geq\varepsilon$, we have $d^*\leq\#\{i\in[d]\colon\alpha_i\leq\ln(1/\varepsilon)\}$.

\begin{theorem}\label{thm:cost-exp}
  Assume exponential decaying coefficients~\eqref{eq:exp-decay}. Then
  \[
    S(\varepsilon)\leq U\coloneqq\prod_{\ell=1}^{d^*}\left(\frac{\ln(1/\varepsilon)}{\ell\,\alpha_{\ell}}+1\right),
  \]
  and Algorithm~\ref{alg:DIS} requires at most $4d^*S(\varepsilon)+1\leq4d^*U+1$ floating-point operations. If
  \eqref{eq:exp-decay} holds with equality, then additionally
  \[
    U\leq e^\kappa S(\varepsilon),\qquad\kappa\coloneqq\frac{1}{\ln(1/\varepsilon)}\sum_{\ell=1}^{d^*}\ell\,\alpha_{\ell}.
  \]
\end{theorem}

\begin{proof}
  Since $\Lambda^{\mathrm{TD}}(\varepsilon)$ is defined with the parameters in increasing order,
  \cite[Lemma~4.3]{AdGrMa24} gives
  \[
    \prod_{\ell=1}^{d^*}\frac{\ln(1/\varepsilon)}{\ell\,\alpha_{\ell}}\leq|\Lambda^{\mathrm{TD}}(\varepsilon)|\leq U,
  \]
  and hence $S(\varepsilon)\leq U$. The cost bound follows from Theorem~\ref{thm:DIS-cost}. Under equality in
  \eqref{eq:exp-decay}, the lower bound yields
  $U/S(\varepsilon)\leq\prod_{\ell=1}^{d^*}\big(1+\frac{\ell\alpha_{\ell}}{\ln(1/\varepsilon)}\big)\leq e^\kappa$.
\end{proof}

 The quantity $\kappa$ measures how many dimensions are only \emph{weakly} active, i.e., have
  $\alpha_\ell$ close to the activation threshold $\ln(1/\varepsilon)$. For fixed $d$ we have $\kappa\to 0$ as
  $\varepsilon\to 0$, so that $U$ and $S(\epsilon)$ are of the same order. Overall, this result demonstrates that, for fixed $\alpha_i$, the computational cost is at worst $\mathcal{O} ( \ln(1/\eps)^{d^*} )$ as $\eps \rightarrow 0$.

\subsubsection*{Algebraic decay.}
Assume algebraic decay of the one-dimensional coefficients,
\begin{equation}\label{eq:alg-decay}
  |c_n(f_i)| \leq (1+n)^{-\alpha_i}, \qquad n\in\mathbb{N}_0,\; i\in[d],
\end{equation}
and label the active dimensions $1,\dots,d^*$ in the order in which they are processed by
Algorithm~\ref{alg:DIS}, such that
\begin{equation}\label{eq:alg-order}
  \alpha_1>\alpha_2>\dots>\alpha_{d^*}>0 .
\end{equation}
If \eqref{eq:alg-decay} holds with equality, then $c_{\mathrm{sec},i}=2^{-\alpha_i}$, so that the sorting in
Algorithm~\ref{alg:DIS_pre} by increasing $c_{\mathrm{sec},i}$ produces exactly the ordering
\eqref{eq:alg-order}, i.e., the weakest dimension is processed first and the strongest last.
Then $\Lambda_i$ is contained in the anisotropic hyperbolic cross
\[
  \Lambda^{\text{HC}}_i(\varepsilon) \coloneqq \Big\{ \bm{n}\in\mathbb{N}_0^i \;:\;
  \prod_{k=1}^{i}(1+n_k)^{\alpha_k}\leq\frac1\varepsilon \Big\},
\]
with equality if \eqref{eq:alg-decay} holds with equality. Since $\max_{n\neq0}(1+n)^{-\alpha_i} = 2^{-\alpha_i}$,
a dimension $i$ can only be active if $2^{-\alpha_i}\geq\varepsilon$, i.e.,
\begin{equation}\label{eq:dstar-alg}
  d^* \leq \#\{ i\in[d] : \alpha_i\leq\log_2(1/\varepsilon) \}.
\end{equation}

\begin{lemma}\label{lem:HC-card}
  Under the assumption \eqref{eq:alg-order}, for all $i\in[d^*]$ and $0<\varepsilon\leq 1$,
  \[
    \big\lfloor \varepsilon^{-1/\alpha_i} \big\rfloor
    \;\leq\; |\Lambda^{\text{HC}}_i(\varepsilon)| \;\leq\;
    \varepsilon^{-1/\alpha_i}\, Z_i,
    \qquad
    Z_i \coloneqq \prod_{k=1}^{i-1}\zeta\Big(\frac{\alpha_k}{\alpha_i}\Big),
  \]
  where $\zeta$ denotes the Riemann zeta function and $Z_1\coloneqq 1$.
\end{lemma}

\begin{proof}
  By \eqref{eq:alg-order}, $\alpha_i$ is the smallest parameter among $\alpha_1,\dots,\alpha_i$.
  The lower bound follows by counting the indices $(0,\dots,0,n_i)$ with $(1+n_i)^{\alpha_i}\leq 1/\varepsilon$.
  For the upper bound, fix $(n_1,\dots,n_{i-1})\in\mathbb{N}_0^{i-1}$. The number of $n_i\in\mathbb{N}_0$ for
  which $(n_1,\dots,n_i)\in\Lambda^{\text{HC}}_i(\varepsilon)$ is the number of $n_i$ with
  \[
    1+n_i \leq \Big(\varepsilon\prod_{k=1}^{i-1}(1+n_k)^{\alpha_k}\Big)^{-1/\alpha_i},
  \]
  which is at most the right-hand side. Summing over $(n_1,\dots,n_{i-1})$ gives
  \[
    |\Lambda^{\text{HC}}_i(\varepsilon)| \leq \varepsilon^{-1/\alpha_i}\prod_{k=1}^{i-1}\sum_{m=1}^{\infty} m^{-\alpha_k/\alpha_i}
    = \varepsilon^{-1/\alpha_i}\prod_{k=1}^{i-1}\zeta\Big(\frac{\alpha_k}{\alpha_i}\Big),
  \]
  where all series converge since $\alpha_k/\alpha_i>1$ for $k<i$.
\end{proof}

\begin{theorem}\label{thm:cost-alg}
  Assume algebraic decay \eqref{eq:alg-decay} with the ordering \eqref{eq:alg-order}. Then
  $S(\varepsilon)\leq\varepsilon^{-1/\alpha_{d^*}}Z_{d^*}$, and the iterative part of Algorithm~\ref{alg:DIS}
  requires
  \[
    4 \sum_{i=1}^{d^*} \epsilon^{-1/\alpha_i}\,Z_i +1
    =
   4 \epsilon^{-1/\alpha_{d^*}}\,R(\varepsilon) +1,
    \qquad
    R(\varepsilon)\coloneqq\sum_{i=1}^{d^*}\varepsilon^{\,1/\alpha_{d^*}-1/\alpha_i}\,Z_i ,
  \]
  operations. If \eqref{eq:alg-decay} holds with equality, then
  $S(\varepsilon)\asymp\varepsilon^{-1/\alpha_{d^*}}$.
\end{theorem}

\begin{proof}
  Since $\Lambda_i\subseteq\Lambda^{\text{HC}}_i(\varepsilon)$, Lemma~\ref{lem:HC-card} gives
  $|\Lambda_i|\leq\varepsilon^{-1/\alpha_i}Z_i$ for all $i\in[d^*]$, and in particular
  $S(\varepsilon)=|\Lambda_{d^*}|\leq\varepsilon^{-1/\alpha_{d^*}}Z_{d^*}$. Inserting these bounds into
 Theorem~\ref{thm:DIS-cost} yields the first cost bound.
  Under equality in \eqref{eq:alg-decay} we have $\Lambda_{d^*}=\Lambda^{\text{HC}}_{d^*}(\varepsilon)$, and
  the lower bound of Lemma~\ref{lem:HC-card} together with $\lfloor x\rfloor\geq x/2$ for $x\geq1$ gives
  $\varepsilon^{-1/\alpha_{d^*}}\leq 2S(\varepsilon)$.
\end{proof}

This result demonstrates that the computational cost is at most $\mathcal{O}(\epsilon^{-1/\alpha_{d^*}})$ as $\eps \rightarrow 0$ for fixed $d$ and $\alpha_i$.

\begin{remark}\label{rem:ties}
  Lemma~\ref{lem:HC-card} and Theorem~\ref{thm:cost-alg} require the strict ordering
  \eqref{eq:alg-order}: if $\alpha_k=\alpha_i$ for some $k<i$, then $Z_i$ contains the factor
  $\zeta(1)=\infty$. In this case the cardinality carries
  logarithmic factors.
For example, in the isotropic case $\alpha_1=\dots=\alpha_{d^*}=\alpha$ we have
  $|\Lambda_i|\leq\varepsilon^{-1/\alpha}\big(1+\alpha^{-1}\ln(1/\varepsilon)\big)^{i-1}$. By
  Theorem~\ref{thm:DIS-cost}, Algorithm~\ref{alg:DIS} then requires at most
  $4\sum_{i=1}^{d^*}\varepsilon^{-1/\alpha}\big(1+\alpha^{-1}\ln(1/\varepsilon)\big)^{i-1}+1$
  floating-point operations. 
\end{remark}

\subsection{The connection between the sparsity $s$ and the truncation parameter $\epsilon$}\label{sec:eps_s}

Algorithm~\ref{alg:DIS} computes the index set $\Lambda(\varepsilon,f)$ for a given threshold $\varepsilon$.
As discussed, one is usually interested in the best $s$-term approximation for a given sparsity $s$ in practice.
Throughout this section, $\varepsilon$ denotes the rescaled threshold as in Algorithm~\ref{alg:DIS_pre}. The
original threshold is obtained by multiplying with $P=\prod_{i=1}^d c_{\max,i}$. Denote the non-increasing rearrangement of the coefficients $\bm c_{\bm n}$ by $\bm c^\star_{\bm n}$ and the $s$-th coefficient of $\bm c^\star_{\bm n}$ by $\eps^\star(s)\coloneqq c_s^\star$. Then, $S(\eps^\star(s))\geq s$ and $\Lambda(s,f)\subseteq \Lambda(\eps^\star(s),f)$, with equality holding whenever there are no ties.

Since $\varepsilon^\star(s)$ is not known in advance, a simple strategy is to start with $\varepsilon=1$ and to
decrease it by a factor $q<1$ until $S(\varepsilon)\geq s$. This requires
several calls of Algorithm~\ref{alg:DIS}, and the last call may be much more
expensive than necessary. Table~\ref{tab:naive-search} shows the dilemma of the naive search. For $q$ close to $1$, the overshoot is
small, but many calls of Algorithm~\ref{alg:DIS} are required. For small $q$, only a few calls are needed, but the growth factor of the last step is
large, so that the final index set may be much larger than required. Whether the actual overshoot is small, as for $q=0.1$, depends on where $s$ falls between
two consecutive values $S(q^{T-1})$ and $S(q^T)$ and cannot be controlled. 
\begin{table}[ht]
  \centering

  \begin{tabular}{r rr rr}
    \toprule
    & \multicolumn{2}{c}{algebraic decay} & \multicolumn{2}{c}{exponential decay} \\
    \cmidrule(lr){2-3}\cmidrule(lr){4-5}
    $q$ & $T$ & $g_T$ &  $T$ & $g_T$ \\
    \midrule
    0.9  & 62 & 1.16    & 108 & 1.10   \\
    0.8  & 29 & 1.38     & 51  & 1.22   \\
    0.7  & 19 & 1.66     & 32  & 1.37   \\
    0.5  & 10 & 2.69     & 17  & 1.83   \\
    0.1  & 3  & 26.83    & 5   & 9.31  \\
    0.01 & 2  & 719.69  & 3   & 57.67  \\
    \bottomrule
  \end{tabular}
    \caption{Naive threshold search $\varepsilon_t=q^t$ until $S(\varepsilon_t)\geq s=10^4$ for the model cases
    $S(\varepsilon)=\varepsilon^{-1/\alpha}$ with $\alpha=0.7$ (algebraic) and
    $S(\varepsilon)=\ln(1/\varepsilon)^{d^*}/d^*!$ with $d^*=10$ (exponential). We show the number of calls $T$ and 
    the growth factor $g_T = S(q^T)/S(q^{T-1})$ of the last step, which bounds the possible overshoot.}
  \label{tab:naive-search}
\end{table}
This motivates
Algorithm~\ref{alg:eps}, which uses a few cheap calibration steps to extrapolate a threshold with
$S(\varepsilon)\approx s$. The form of the
extrapolation is motivated by the results of Section~\ref{sec:complexity}. This leads to the linear regression models
\begin{align}
  \ln(1/\varepsilon_t) &= a_1\,|\Lambda(\varepsilon_t,f)|^{1/\hat d} + a_2
  && \text{(exponential decay)}, \label{eq:fit-exp}\\
  \ln(1/\varepsilon_t) &= a_1\,\ln|\Lambda(\varepsilon_t,f)| + a_2
  && \text{(algebraic decay)}, \label{eq:fit-alg}
\end{align}
for the calibration data $\big(\varepsilon_t,|\Lambda(\varepsilon_t,f)|\big)$, $t=1,\dots,T$. Inserting
$|\Lambda|=s$ into the fitted model yields the predicted threshold. Since the number of active dimensions
increases as $\varepsilon$ decreases, we use $\hat d=d^*(\varepsilon_T)$ in \eqref{eq:fit-exp}. The model is
therefore only a heuristic. The type of decay can be determined from the one-dimensional coefficients, which
are available from Algorithm~\ref{alg:DIS_pre}. In the algebraic case, the fitted slope $a_1$ is an estimate
of $\alpha_{d^*}$, which can be compared with the decay of the one-dimensional coefficients of the strongest
dimension. As the prediction is not guaranteed to satisfy $S(\varepsilon)\geq s$, we decrease $\varepsilon$
further by the factor $q$ until this holds. The procedure is summarized in Algorithm~\ref{alg:eps}.

\begin{algorithm}[tb]  
  \DontPrintSemicolon
  \SetKwInOut{Input}{Inputs}\SetKwInOut{Output}{Outputs}
  \SetKwFunction{Select}{Select}
  \caption{Computing the best $s$-term index set for a given sparsity}\label{alg:eps}
  \Input{sparsity $s$, output of Algorithm~\ref{alg:DIS_pre}, reduction factor $q\in(0,1)$,
    number of calibration steps $T$, $\texttt{mode}\in\{\texttt{exp},\texttt{poly}\}$}\label{alg:DIS_s}
  \Output{best $s$-term index set $\Lambda(s,f)$ }
  \BlankLine
  \tcp{Calibration}
  \For{$t=1,\dots,T$}{
    $\varepsilon_t\gets q^t$, \quad compute $\Lambda(\varepsilon_t,f)$ with Algorithm~\ref{alg:DIS}\;
    \lIf{$|\Lambda(\varepsilon_t,f)|\geq s$}{\Return $\varepsilon_t$, \Select{$\Lambda(\varepsilon_t,f)$}}
  }
  \BlankLine
  \tcp{Extrapolation, using all $t$ with $|\Lambda(\varepsilon_t,f)|\geq2$}
  \uIf{$\texttt{mode}=\texttt{exp}$}{
    $\hat d\gets d^*(\varepsilon_T)$\;
    Fit $a_1,a_2$ in $\ln(1/\varepsilon_t)=a_1|\Lambda(\varepsilon_t,f)|^{1/\hat d}+a_2$ by least squares\;
    $\varepsilon\gets\e^{-a_1s^{1/\hat d}-a_2}$\;
  }
  \ElseIf{$\texttt{mode}=\texttt{poly}$}{
    Fit $a_1,a_2$ in $\ln(1/\varepsilon_t)=a_1\ln|\Lambda(\varepsilon_t,f)|+a_2$ by least squares\;
    $\varepsilon\gets\e^{-a_1\ln(s)-a_2}$\;
  }
  $\varepsilon\gets\min\{\varepsilon,\,q^{T+1}\}$ \;
  compute $\Lambda(\varepsilon,f)$ with
    Algorithm~\ref{alg:DIS}\;
  \BlankLine
  \tcp{Correction}
  \While{$|\Lambda(\varepsilon,f)|<s$}{
    $\varepsilon\gets q\,\varepsilon$, \quad compute $\Lambda(\varepsilon,f)$ with Algorithm~\ref{alg:DIS}\;
  }
  compute $\Lambda(s,f)$ as a subset of $\Lambda(\eps,f)$ containing $s$ largest absolute coefficients\;
  \Return $\varepsilon$, $\Lambda(s,f)$
  \BlankLine
\end{algorithm}

\begin{remark}
  The output of Algorithm~\ref{alg:eps} is always a best $s$-term index set, independently of the quality of
  the extrapolation, since the correction loop terminates only once $S(\varepsilon)\geq s$. The extrapolation
  only affects the computational cost. The calibration steps are cheap, since
  $S(q^t)$ is small for small $t$, and all calls of Algorithm~\ref{alg:DIS} use the same precomputed data from
  Algorithm~\ref{alg:DIS_pre}.
\end{remark}

\subsection{Computation time}
\begin{figure}[htbp]
     \centering
     \begin{subfigure}[b]{0.32\textwidth}
         \centering
         \includegraphics[width=\textwidth]{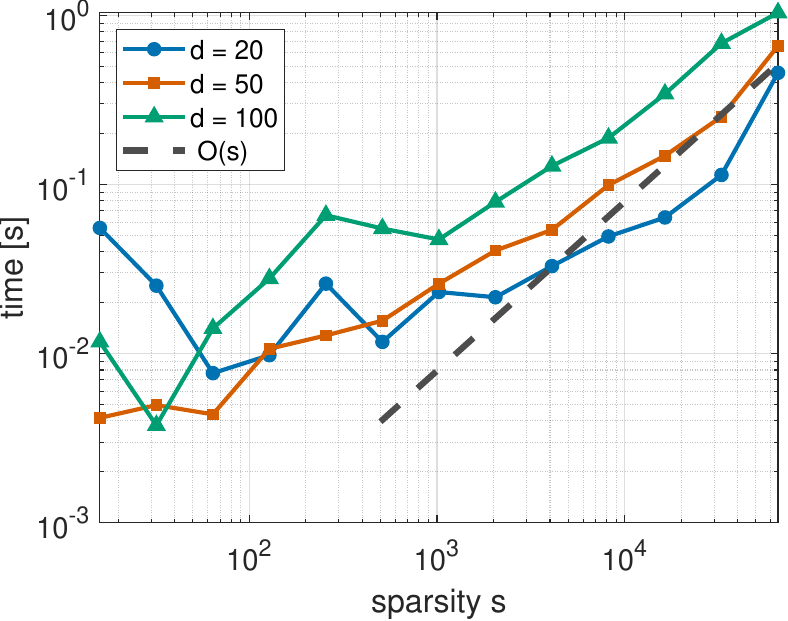}
         \caption{$f_1$}
     \end{subfigure}
     \begin{subfigure}[b]{0.32\textwidth}
         \centering
         \includegraphics[width=\textwidth]{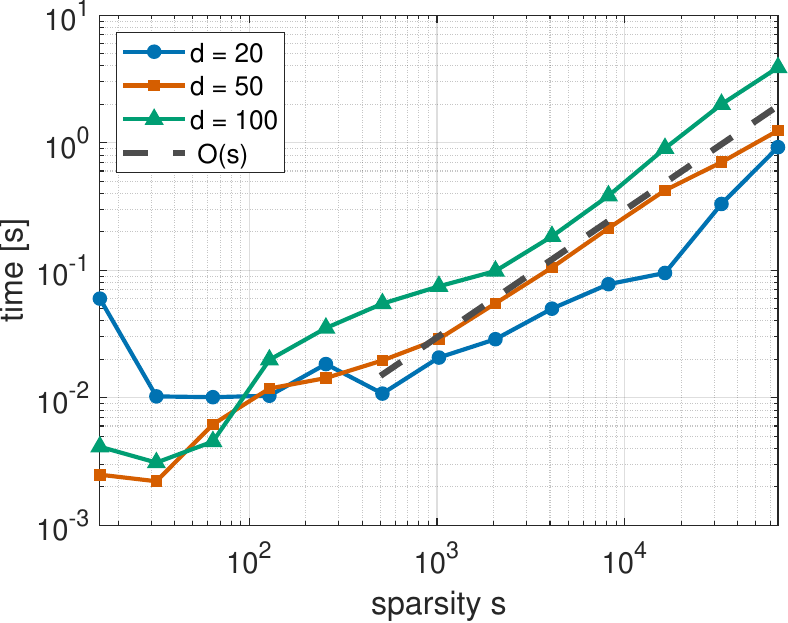}
         \caption{$f_2$}
     \end{subfigure}\\
       \begin{subfigure}[b]{0.32\textwidth}
         \centering
         \includegraphics[width=\textwidth]{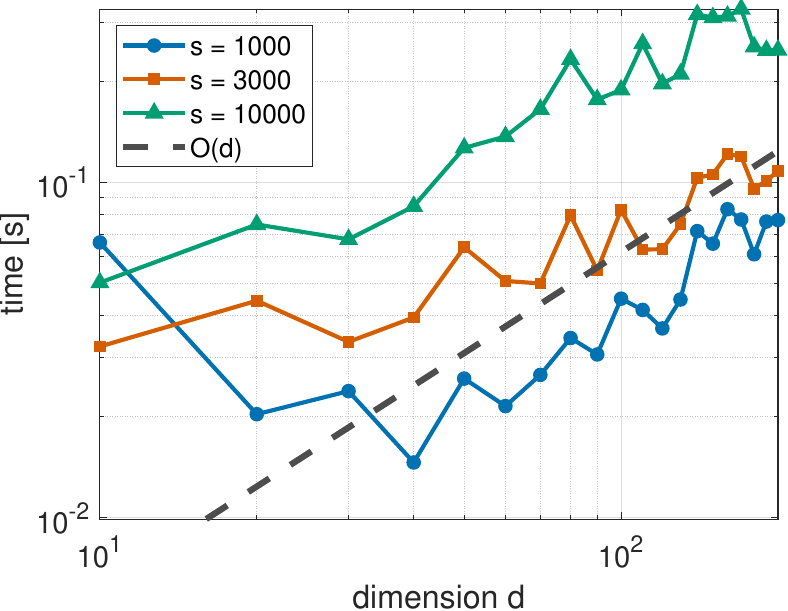}
         \caption{$f_1$}
     \end{subfigure}
     \begin{subfigure}[b]{0.33\textwidth}
         \centering
         \includegraphics[width=\textwidth]{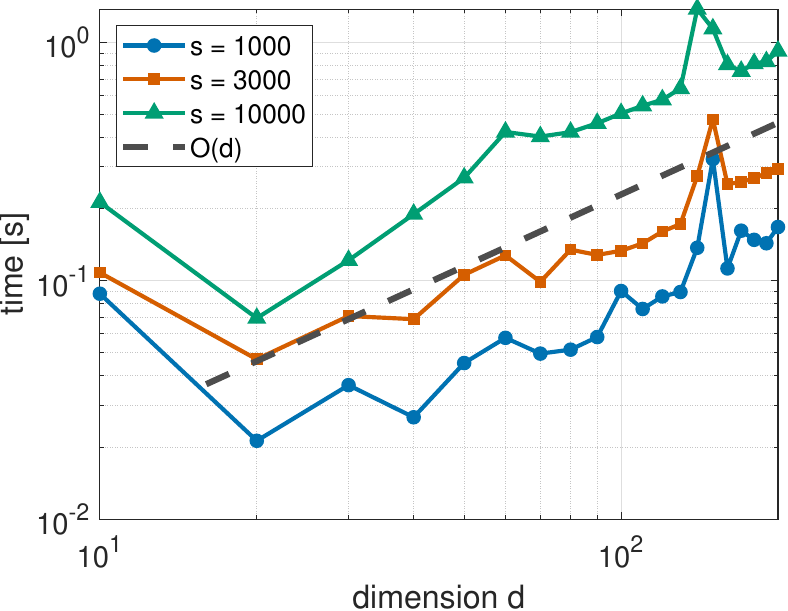}
         \caption{$f_2$}
     \end{subfigure}

     \caption{The dependence of the computing time of Algorithm~\ref{alg:DIS_s} on the sparsity $s$ for fixed dimension~$d$ (top row) and dependence on the dimension for fixed sparsity~$s$ (bottom row).}
     \label{fig:time_d_s}
\end{figure}

In Figure~\ref{fig:time_d_s} we plot the computation time of Algorithm~\ref{alg:eps}, i.e.\ all calls of Algorithm~\ref{alg:DIS} for the functions $f_1$ and $f_2$ defined in~\eqref{eq:f_1} and \eqref{eq:f_2}. The precomputation in Algorithm~\ref{alg:DIS_pre} and the computation of the one-dimensional
coefficients are not included, since they are performed only once and are
independent of $s$. Figure~\ref{fig:time_d_s} shows the computation time as a function of the
sparsity $s$ for the dimensions $d \in \{20, 50, 100\}$. The computation time grows not faster than linearly in $s$. This is in agreement with Theorem~\ref{thm:DIS-cost}, which states that the cost is of order
$\mathcal{O}(d^* S(\varepsilon))$. These experiments confirm the effectiveness of DIS even in high dimensions. In a matter of seconds, we are able to compute best $s$-term approximations for functions of $d = 100$ variables for values of $s$ up to $s = 10^5$.

\par

\section{Holomorphic functions and Legendre polynomials}\label{sec:legendre}
Having introduced the DIS algorithm, in this section we apply it to examine the convergence of best $s$-term approximations to holomorphic functions using Legendre polynomials.
In Section~\ref{sec:legendre} we first state known results about error estimates for Legendre polynomial approximation. In Section~\ref{sec:DIS_holomorph} we study the consequences of applying our DIS algorithm to holomorphic functions, especially that the algorithm calculates the best $s$-term approximation even for infinite-dimensional functions. We finish the section with some numerical examples. 
\subsection{Known results about holomorphic functions}
First, we introduce the notations of holomorphic functions and the Bernstein ellipse, for more details see also~\cite{Ad22}.
\begin{definition}
Let $\Omega \subset \C^d$ be an open set. A function $f\colon \Omega\rightarrow \C$ is \textbf{holomorphic in $\Omega$}, if the following limit exists for any $\bm z\in \Omega$ and any $j\in[d]$,
\[\frac{f(\bm z+h\bm e_j)-f(\bm z)}{h},\]
where $\bm e_j$ is the $j$th element of the canonical basis in $\R^d$.
\end{definition}
\begin{definition}
The one-dimensional \textbf{filled-in Bernstein ellipse} of parameter $\rho$ is defined as 
\[\mc{ E}_{\rho} = \left\{\frac{z+z^{-1}}{2}\mid z\in \C, 1\leq |z|\leq \rho \right\}.\]
In the $d$-dimensional case, given $\bm \rho=(\rho_i)_{i=1}^d\in\R^d$ with $\rho_i >1$, we define the filled-in Bernstein polyellipse of parameter $\bm \rho$ via Cartesian product as 
\[\mc E_{\bm \rho} = \mc E_{\rho_1} \times \cdots \times \mc E_{\rho_d}.\]
\end{definition}
If $f$ admits a holomorphic extension to a filled-in Bernstein polyellipse $\mc E_{\bm \rho}$, the corresponding parameter $\bm \rho$ can be used as a measure of its anisotropic regularity. Indeed, the larger the parameter $\rho_j$, the more regular $f$
in the variable $x_j$.\par
Next, we collect some results about the decay of the best $s$-term approximation for holomorphic functions. In finite dimensions, exponential decay was shown by the following.

\begin{theorem}[Theorem 3.21 in~\cite{Ad22}]\label{thm:expo_decay2}
    Let $f\colon [-1,1]^d\rightarrow \C$ be holomorphic on the Bernstein ellipse $\mc E_{\bm \rho}$ with $\bm \rho>\bm 1$, and suppose that $0<p\leq2$. Then its Legendre coefficients $\bm c\in \ell_p$. 
    Moreover, for every $\epsilon>0$ there exists $\overline s = \overline s(d,\epsilon,p,\bm \rho)\geq 2$, such that for every $s\geq \overline s$, there is a multi-index set $\Lambda\subset \N^d_0$ of cardinality at most $s$ for which
    \begin{align*}
    \sigma_s(\bm c)_p\leq \norm{\bm c-\bm c_\Lambda}_p \leq \norm{f}_{L_\infty(\mc E(\bm \rho))}C(\epsilon)^{1/p} s^{1/p}\exp\left(-\left(\frac{sd!\prod_{i=1}^d \ln(\rho_i)}{1+\epsilon}\right)^{1/d}\right),
    \end{align*}
where $C(\epsilon)=\frac{\e^2(2\e+2\e\epsilon -1)}{(\e-1)(1+\epsilon)}$.
\end{theorem}
The practical problems with this theorem are twofold. First, there is the sparsity $\overline s$, such that the error bound holds for all $s\geq \overline{s}$. This threshold $\overline s$ can not be calculated exactly, but it grows with the dimension $d$. For large $d$, the regime $s\geq \overline{s}$ might be never encountered in a feasible range for the sparsity $s$, such that exponential decay is not guaranteed for high dimensions. Second, as the bound is exponential in $s^{1/d}$, the decay rate decreases for large $d$.

\par
However, it is possible to establish algebraic rates of convergence for the best $s$-term approximation that are nonasymptotic (i.e., they hold for all $s \in \mathbb{N}_0$) and whose rate does not deteriorate with dimension. These rates, which are presented in the following theorem, also hold for functions of countably-many variables.

\begin{theorem}[Theorem 3.28 in~\cite{Ad22}]\label{thm:algebraic_decay_infinite}
    Let $f\colon [-1,1]^{\N}\rightarrow \C$ be holomorphic on the Bernstein ellipse $\mc E_{\bm \rho}$ with $\bm \rho>\bm 1$.
    Then its Legendre coefficients $\bm c=(c_{\bm n})_{\bm n}$ satisfy the following estimates for every $\bm n$,
    \begin{equation}\label{eq:norm_c_n}
    |c_{\bm n}|\leq \norm{f}_{L_\infty(\mc E_{\bm \rho})}\left(\prod_{i\in \supp(\bm n) }\xi(\rho_i) \sqrt{2n_i+1}\right)\bm \rho^{-\bm n},
    \end{equation}
    where $\xi(t) = \min\{2t,\tfrac{\pi}{2}(t+t^{-1})\}/(t-1)$ for every $t>1$.\\
    Furthermore, suppose that there exist $0<p<1$, $\bm b \in \ell_p$ with $\bm b>\bm 0$ and $\epsilon>0$ such that $f$ is holomorphic for every sequence $\bm \rho >1$ for which
    \begin{equation}\label{eq:sum_b} 
    \sum_{i=1}^\infty \left(\frac{\rho_i+\rho_i^{-1}}{2}-1\right)b_i \leq \epsilon .
    \end{equation}
    Then, there exists $0<C(\bm b,\epsilon,p)<\infty$, such that the following best $s$-term decay rate holds for every $p\leq q<\infty$ and every $s\in \N_0$,
    \[\sigma_{s}(\bm c)_q \leq \frac{\norm{f}_{L_\infty(\mc R_{\bm b,\epsilon})}C(\bm b,\epsilon,p)}{(s+1)^{\tfrac 1p-\tfrac 1q}},\]
    where 
    \[\mc R_{\bm b,\epsilon} = \cup\left\{\mc E_{\bm \rho}\mid \bm \rho \geq 1, \bm\rho \text{ satisfies }\eqref{eq:sum_b} \right\}\subseteq \C^{\N}.\]
\end{theorem}

A function that is holomorphic in $\mc R_{\bm b,\epsilon}$ is often referred to as $(\bm b,\epsilon)$-holomorphic~\cite{ChCoSc15,CoDe15,Ad22}. Note that if $f : [-1,1]^{d} \rightarrow \mathbb{C}$ is holomorphic in a Bernstein ellipse $\mathcal{E}_{\bm \rho} = \mathcal{E}_{\rho_1} \times \cdots \times \mathcal{E}_{\rho_d}$, then it (or more precisely, its extension to $[-1,1]^{\mathbb{N}}$) is $(\bm b,\epsilon)$-holomorphic, with $b_i = \epsilon ((\rho_i + 1/\rho_i)/2-1)^{-1}$, $i \in [d]$, and $b_i = 0$ otherwise. Hence the bounds in Theorem \ref{thm:algebraic_decay_infinite} apply. In particular, for such a function, one has $\bm{b} \in \ell_p$ for all $0 < p <1$.

\subsection{DIS algorithm for infinite-dimensional holomorphic functions} \label{sec:DIS_holomorph}
Algorithm~\ref{alg:DIS} calculates the best $s$-term approximation in finite dimensions. In general, numerically a best $s$-term approximation is a finite-dimensional approximation. The following theorem shows that an infinite-dimensional holomorphic function is approximated by a suitable finite-dimensional function. This underpins our procedure for finding the best $s$-term approximation in Algorithm~\ref{alg:DIS}. Therefore, it can be also applied to infinite-dimensional functions to compute the exact best $s$-term approximation also in this case, if the effective dimension $d^*$ is chosen large enough.

\begin{theorem}\label{thm:inf_to_finite}
     Let $f=\prod_{i=1}^\infty f_i\colon[-1,1]^{\N}\to\C$ be separable and holomorphic on the Bernstein
  polyellipse $\mc E_{\bm\rho}$ with $\bm\rho>\bm1$ and $\|f\|_{L^\infty(\mc E_{\bm\rho})}<\infty$, where
  the variables are ordered as $\rho_1\leq\rho_2\leq\cdots$.
  For $\rho>1$ we define
\begin{equation}\label{eq:def_h}
  H(\rho) \coloneqq \max_{k\in\N} \sqrt{2k+1}\,\rho^{-k},
  \qquad
  h(\rho) \coloneqq \xi(\rho)\,H(\rho),
\end{equation}
with $\xi$ as in Theorem~\ref{thm:algebraic_decay_infinite}. Furthermore, define
\begin{equation}\label{eq:def_G}
  G(\bm\rho) \coloneqq \prod_{i=1}^\infty \max\{1,h(\rho_i)\}.
\end{equation}
 Let $\epsilon>0$ and
  $d\in\N$ be such that
  \begin{equation}\label{eq:eps_assumption}
    \epsilon > \|f\|_{L^\infty(\mc E_{\bm\rho})}\; G(\bm\rho)\; h(\rho_{d+1}).
  \end{equation}
  Then every index $\bm n =(n_i)_{i\in \N}$ with $|c_{\bm n}(f)|\geq\epsilon$ satisfies $\supp\bm n\subseteq[d]$.
  Consequently,
  \[
    \Lambda(\epsilon,f) = \big\{ (\bm n,\bm0) \;:\; \bm n\in\Lambda(\epsilon,f_{[d]}) \big\},
    \qquad
    f_{[d]} \coloneqq C_d\prod_{i=1}^d f_i,
    \quad
    C_d \coloneqq \prod_{i=d+1}^\infty c_0(f_i),
  \]
  i.e., Algorithm~\ref{alg:DIS} applied to the $d$-variate separable function $f_{[d]}$ returns exactly
  the index set $\Lambda(\epsilon,f)$ of the infinite-dimensional function $f$.
\end{theorem}

Note that this theorem only requires holomorphy in a single Bernstein ellipse, rather than the previously-considered $(\bm{b},\epsilon)$-holomorphy assumption, which requires holomorphy in all Bernstein ellipses satisfying \eqref{eq:sum_b}.

\begin{proof}
Let $a_k\coloneqq \sqrt{2k+1}\,\rho^{-k}$. Then
  \[
    \frac{a_{k+1}}{a_k} = \sqrt{\frac{2k+3}{2k+1}}\;\frac1\rho > 1
    \quad\Longleftrightarrow\quad
    k < \frac{3-\rho^2}{2(\rho^2-1)} \eqqcolon\kappa(\rho).
  \]
  Hence $(a_k)_{k\in\N_0}$ increases for $k<\kappa(\rho)$ and is nonincreasing afterwards, so that its
  maximum over $k\in\N_0$ is attained at $\lceil\kappa(\rho)\rceil$ if $\kappa(\rho)>0$. Hence, the maximum in~\eqref{eq:def_h} is attained at
      \[
        k^*(\rho) = \max\Big\{1,\Big\lceil\frac{3-\rho^2}{2(\rho^2-1)}\Big\rceil\Big\}.
      \]
      In particular, $H(\rho) = \sqrt3\,\rho^{-1}$ and $h(\rho)=\sqrt3\,\xi(\rho)\rho^{-1}$ for all
      $\rho\geq\sqrt3$.\par

 The quantity $h(\rho_i)$ is the largest value the $i$-th factor in the bound~\eqref{eq:norm_c_n} can attain if $n_i\neq0$. 
For $\rho\geq\sqrt3$ we have $\xi(\rho)\leq\frac\pi2(\rho+\rho^{-1})/(\rho-1)$, and the
  right-hand side is decreasing in $\rho$. Evaluating it at $\rho=\sqrt3$ gives
  \[
    h(\rho) = \frac{\sqrt3\,\xi(\rho)}{\rho}
    \leq \frac{\sqrt3}{\rho}\cdot\frac\pi2\cdot\frac{\sqrt3+1/\sqrt3}{\sqrt3-1}
    = \frac{2\pi}{(\sqrt3-1)\rho}.
  \]

Since $h(\rho)\to0$ as $\rho\to\infty$, the constant $G(\bm\rho)$
is finite whenever $\rho_i\to\infty$, because then only finitely many factors differ from $1$. \par

    Let $\bm n =(n_i)_{i\in \N}$ with $n_j\neq0$ for some $j>d$. For every $i\in\supp\bm n$ we have
  $\xi(\rho_i)\sqrt{2n_i+1}\,\rho_i^{-n_i}\leq h(\rho_i)$ by the definition~\eqref{eq:def_h}, since
  $n_i\geq1$. Hence the bound~\eqref{eq:norm_c_n} yields
  \[
    |c_{\bm n}(f)|
    \leq \|f\|_{L^\infty(\mc E_{\bm\rho})}\prod_{i\in\supp\bm n} h(\rho_i)
    \leq \|f\|_{L^\infty(\mc E_{\bm\rho})}\; h(\rho_j)\prod_{i\neq j}\max\{1,h(\rho_i)\}
    \leq \|f\|_{L^\infty(\mc E_{\bm\rho})}\; G(\bm\rho)\; h(\rho_j).
  \]
  Since $j\geq d+1$ and the $\rho_i$ are ordered, we have
  $h(\rho_j)\leq h(\rho_{d+1})$, and~\eqref{eq:eps_assumption} implies $|c_{\bm n}(f)|<\epsilon$. This proves
  the first statement.

  For the second statement, note that by separability every $\bm n$ with $\supp\bm n\subseteq[d]$
  satisfies
  \[
    c_{(\bm n,\bm0)}(f) = \prod_{i=1}^d c_{n_i}(f_i)\prod_{i=d+1}^\infty c_0(f_i) = c_{\bm n}(f_{[d]}).
  \]
  Together with the first statement, this shows that $(\bm n,\bm 0)\in\Lambda(\epsilon,f)$ if and only if
  $\bm n\in\Lambda(\epsilon,f_{[d]})$, and that $\Lambda(\epsilon,f)$ contains no other indices. The claim
  about Algorithm~\ref{alg:DIS} then follows from Theorem~\ref{thm:DIS-correct}.
\end{proof}

To illustrate, we now specialize the previous theorem to the case where the ellipse parameters $\rho_i$ grow algebraically in $i$.

\begin{corollary}\label{cor:choice_d}
  Under the assumptions of Theorem~\ref{thm:inf_to_finite}, suppose that $\rho_i\geq c\,i^\beta\geq\sqrt3$
  for all $i\geq i_0$ and some $c,\beta>0$. Then~\eqref{eq:eps_assumption} holds for all
  \[
    d \geq \max\Big\{ i_0,\; \Big(\frac{2\pi\, \|f\|_{L^\infty(\mc E_{\bm\rho})}\,G(\bm\rho)}{(\sqrt3-1) \,c\,\epsilon}\Big)^{1/\beta} \Big\},
  \]
In particular, the required effective dimension grows like
  $d(\epsilon)=\mc O(\epsilon^{-1/\beta})$ as $\epsilon\to0$.
\end{corollary}

\begin{proof}
  The proof follows since $h(\rho_{d+1})\leq  \frac{2\pi}{\sqrt3-1}\rho^{-1}_{d+1}\leq \frac{2\pi}{(\sqrt3-1)c\,(d+1)^\beta} $. For the stated $d$, this is smaller
  than $\epsilon/(\|f\|_{L^\infty(\mc E_{\bm\rho})}G(\bm\rho))$.
\end{proof}

\subsection{Numerics for Legendre polynomials}

We now compute the best $s$-term approximation and its error using the DIS algorithm for several functions on $[-1,1]^d$ using Legendre polynomials.

For the calculation of the one-dimensional Legendre coefficients, each one-dimensional function is approximated by its Chebyshev interpolant using Chebfun~\cite{chebfun}. The Chebyshev coefficients of the interpolant are converted into coefficients $c_n(f_i)$ with respect to the classical Legendre polynomials by the fast Chebyshev--Legendre transform~\cite{HaTo14}, implemented in Chebfun. The relative $L^2$-error is estimated by Monte Carlo integration with $10^4$ points drawn independently from the uniform distribution on $[-1,1]^d$.

\subsubsection{Holomorphic function with singularities}\label{sec:f2}

To examine the theory of best $s$-term approximation in the holomorphic case, we plot the same data twice to show the algebraic and exponential decay rates separately. We compare with the theoretic algebraic error $E_{\text{th},\text{al}}$ from Theorem~\ref{thm:algebraic_decay_infinite} and the exponential rate $E_{\text{th},\text{ex}}$ from Theorem~\ref{thm:expo_decay2}, namely 
\begin{align}\label{eq:E_th_ex}
 E_{\text{th},\text{ex}}&= \norm{f}_{L_\infty(\mc E(\bm \rho))} C(\epsilon)^{1/p}   s^{1/p} \exp \left (- s^{1/d} \,r_{\text{th},\exp}\right), \quad \text{ with rate}\quad r_{\text{th},\exp} =  \left( d! \prod^{d}_{i=1} \log(\rho_i)  \right )^{1/d},\\
 E_{\text{th},\text{alg}}&= \frac{C(\bm b,\epsilon,p)}{(s+1)^{\tfrac 1p-\tfrac 1q}}\norm{f}_{L_\infty(\mc R_{\bm b,\epsilon})}  = C\,  s^{-r_{\text{th},\text{alg}}} \text{ with rate} \quad r_{\text{th},\text{alg}} <  \tfrac 1p-\tfrac 1q.
\end{align}
We consider the test function
\begin{equation}
f_1\colon[-1,1]^d \rightarrow \R,\quad f_1(\bm x) = \prod_{i=1}^d \frac{\sqrt{2\delta_i+\delta_i^2}}{x_i+1+\delta_i},\quad \delta_i =i^2.\label{eq:f_1} 
\end{equation}
This function is holomorphic on $[-1,1]^d$ with singularities at any $\bm x$ with $x_i=-1-\delta_i$ for some $i\in [d]$. A larger $\delta_i$ implies a smoother dependence on the variable $x_i$ and smaller $\delta_i$ implies a less smooth dependence. 
The function $f_1$ is holomorphic in any Bernstein polyellipse $\mc E_{\bm{\rho}}$ for $\bm{\rho}$ satisfying $(\rho_i + \rho^{-1}_i)/2 < 1 + \delta_i$, since the left-hand side is major semi-axis length of the Bernstein ellipse $\mc E_{\rho_i}$. This is means $\rho_i < 1+\delta_i+\sqrt{2\delta_i + \delta_i^2} $, which is used for the calculation of the theoretical rate $E_{\text{th,ex}}$ in~\eqref{eq:E_th_ex}.\par

The choice $b_i=\tfrac{\epsilon}{\delta_i}$ for $i\in [d]$ and $b_i=0$ for $i\geq d+1$ implies that $f_1$ is $(\bm{b},\varepsilon)$-holomorphic if $\bm b\in \ell_p$. In particular, when $\delta_i=i^2$, we have $\bm{b} \in \ell_p$ for all $p > 1/2$, and therefore Theorem~\ref{thm:algebraic_decay_infinite} guarantees algebraic convergence with rate arbitrarily close to $E_{\text{th},\text{al}}=\mc O(s^{-3/2})$ in any dimension.

\begin{figure}[htbp]
     \centering
     \begin{subfigure}[b]{\textwidth}
         \centering
         \includegraphics[width=\textwidth]{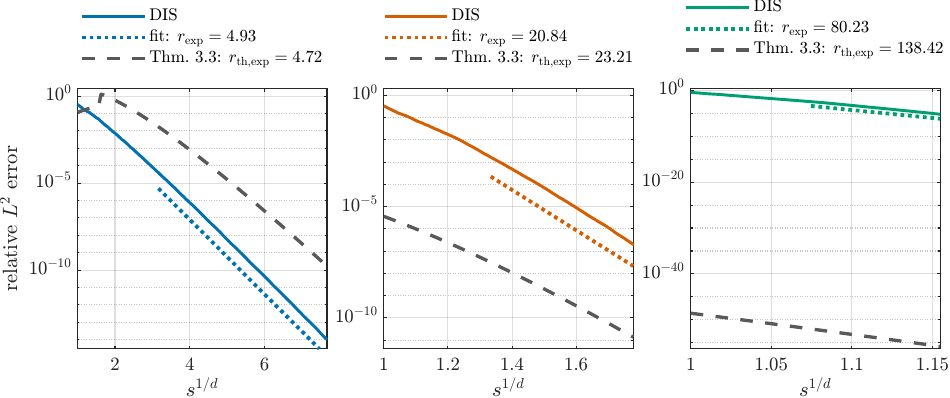}
     \end{subfigure}
     \hfill
     \begin{subfigure}[b]{0.48\textwidth}
         \centering
         \includegraphics[width=\textwidth]{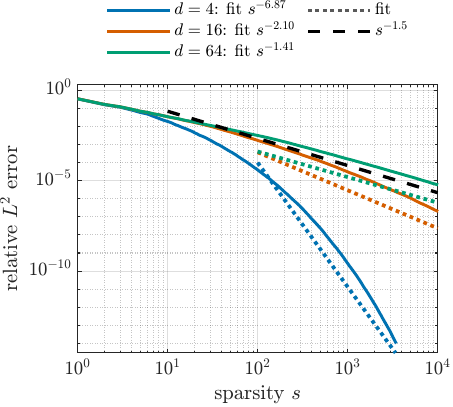}
     \end{subfigure}
     \hfill
     \begin{subfigure}[b]{0.42\textwidth}
         \centering
         \includegraphics[width=\textwidth]{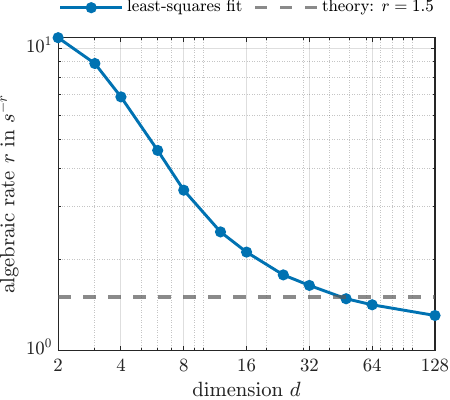}
     \end{subfigure}
     \caption{The error decay rates for the function $f_1$ for different dimension $d$. Top row: Exponential decay rates (left:$d=4$, middle: $d=16$, right: $d=64$.) Bottom row: Algebraic decay rates }
 \label{fig:error_singularity-delta}
\end{figure}

In Figure \ref{fig:error_singularity-delta} we show numerical results for the best $s$-term approximation error derived using Algorithm~\ref{alg:DIS} with Legendre polynomials for the function $f_1$ in various dimensions in the case $\delta_i = i^2$. These results show the transition between the exponential rates (in low dimension) to the algebraic rates (in higher dimension).
In low dimensions the error is closely tracked by the theoretical exponential rate. However, due to its asymptotic nature, as the dimension increases this becomes a poor predictor of the true error, which is increasingly more closely tracked by the dimension-independent algebraic rate. Note that the fitted algebraic rate in $d = 64$ dimensions is 1.41, while the theory predicts an algebraic rate arbitrarily close to 1.5. This reflects the fact that the constant in Theorem \ref{thm:algebraic_decay_infinite} blows up as $p \rightarrow (1/2)^{+}$.

\subsubsection{Anisotropic non-smooth function - algebraic decay}\label{sec:f3}

We now consider the function
\begin{equation}
f_2\colon [-1,1]^d\rightarrow \R,\quad f_2(\bm x) =\prod_{i=1}^d \left(1+\frac{1}{i^2 }|x_i|^{5}\right).\label{eq:f_2}
\end{equation}
This function is not holomorphic, since $|x_i|^5$ is only finitely many times differentiable at
$x_i=0$. Hence, exponential decay of its coefficients cannot be expected. Nonetheless, we can still analyze the convergence of its best $s$-term approximation, as follows.

Its one-dimensional factors are
$f_{2,i}(x)=1+i^{-2}|x|^5$. Since $|x|^5$ is even, only coefficients of even degree are non-zero, and
\[
  c_0(f_{2,i}) = 1+\frac{1}{6i^2},
  \qquad
  c_n(f_{2,i}) = \frac{c_n(|x|^5)}{i^2},\quad n\geq1 .
\]
We have
$|c_n(|x|^5)|\leq  C_5 n^{-6}$ for all $n\geq1$ with respect to the orthonormal Legendre polynomials. 
After rescaling by $c_0(f_{2,i})\geq1$, the coefficients therefore satisfy
\begin{equation}\label{eq:f3-coeff}
  \frac{|c_n(f_{2,i})|}{c_0(f_{2,i})} \leq \frac{C_5 }{i^2\,n^6},\qquad n\geq1,\ i\in\N .
\end{equation}
Let $\bm c$ denote the rescaled coefficients of $f_2$. 
For $p>1/6$, \eqref{eq:f3-coeff} gives
\[
  \|\bm c\|_p^p
  = \prod_{i=1}^d\Big(1+\sum_{n\geq1}\Big|\frac{c_n(f_{2,i})}{c_0(f_{2,i})}\Big|^p\Big)
  \leq \prod_{i=1}^d\Big(1+C_5^p\,\zeta(6p)\,i^{-2p}\Big)
  \leq \exp\Big(C_5^p\,\zeta(6p)\sum_{i=1}^d i^{-2p}\Big) \eqqcolon C_{p,d}^p .
\]
By Stechkin's lemma, $\sigma_s(\bm c)_2\leq\|\bm c\|_p\,s^{1/2-1/p}$,
hence the relative best $s$-term approximation error satisfies
\begin{equation}\label{eq:f3-upper}
  \frac{\sigma_s(f_2)_{L^2}}{\|f_2\|_{L^2}}=\frac{\sigma_s(\bm c)_2}{\|\bm c\|_2}\leq\sigma_s(\bm c)_2 \leq \|\bm c\|_p\,s^{1/2-1/p} \leq C_{p,d}\, s^{-(1/p-1/2)}
  \qquad\text{for all } p>\tfrac16,\ s\in\N
\end{equation}

The behavior of the constant $C_{p,d}$ in $d$ distinguishes two regimes. For $p>1/2$, the series
$\sum_{i}i^{-2p}$ converges, so that $C_{p,d}\leq C_p\coloneqq\exp\big(C_5^p\zeta(6p)\zeta(2p)/p\big)$ is bounded
independently of $d$. This yields every rate below $1.5$ uniformly in $d$, where $C_p\to\infty$ as
$p\to1/2$. For $1/6<p\leq1/2$, the bound \eqref{eq:f3-upper} yields faster rates up to $11/2$, but since the constant $C_{p,d}$ grows exponentially in $d^{1-2p}$, one expects that these rates are only visible for small $d$. In other words, this error decay of the best $s$-term approximation to this function also exhibits a transition as $d$ increases, from faster to slower algebraic rates.

\par
\begin{figure}[htbp]
     \centering
     \begin{subfigure}[b]{0.48\textwidth}
         \centering
         \includegraphics[width=\textwidth]{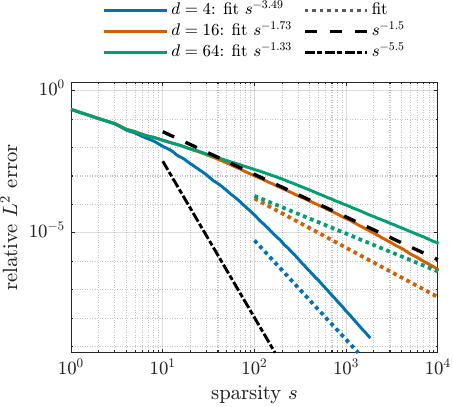}
     \end{subfigure}
     \hfill
     \begin{subfigure}[b]{0.42\textwidth}
         \centering
         \includegraphics[width=\textwidth]{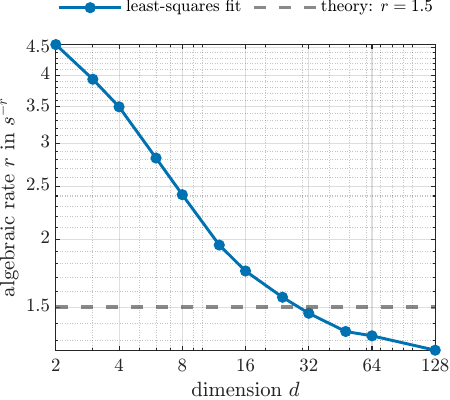}
     \end{subfigure}
     \caption{The algebraic error decay rates for the function $f_2$ for different dimension $d$.}
 \label{fig:f3}
\end{figure}

Figure~\ref{fig:f3} shows the relative best $s$-term approximation error computed with
Algorithm~\ref{alg:DIS}. As the dimension increases, the fitted rates approach the dimension-independent rate $1.5$ of \eqref{eq:f3-upper}. For the largest dimensions, the fitted rates are slightly
below $1.5$. This is consistent with \eqref{eq:f3-upper}, which only guarantees rates strictly smaller than $1.5$ with constants $C_{d,p}$ that blow up as the rate approaches~$1.5$.

\section{Hermite polynomials and ridge functions}\label{sec:hermite}

Having developed the DIS algorithm for separable functions, in this section we introduce a variant of it for ridge functions. We consider the domain $\mathbb{R}^d$ equipped with the standard Gaussian measure and ridge functions of the form $f(\bm x) = g(\bm{a}^{\top} \bm{x})$, where $g : \mathbb{R} \rightarrow \mathbb{R}$ and $\bm{a} \in \mathbb{R}^d$ is fixed.
As an orthonormal basis in $L_2$ with respect to this measure, we employ the multivariate probabilistic Hermite polynomials. 
For a multi-index $\bm n\in \N_0^d$, the (probabilistic) multivariate Hermite polynomials are defined as the tensor product of the one-dimensional orthonormal Hermite polynomials:
\begin{equation}\label{eq:def_Hn}
H_{\bm n}(x) = \prod_{i=1}^d H_{n_i}(x_i), \quad \text{where} \quad H_n(x) = \frac{(-1)^n}{\sqrt{n!}} \e^{x^2/2} \frac{\d^n}{\d x^n} \left( \e^{-x^2/2} \right).
\end{equation}

\subsection{Rotation of Hermite polynomials}
The Gaussian measure is rotational invariant, which means that the ridge direction $\xi=\sum_{i=1}^d a_ix_i$ has the same properties as the coordinate directions. Since the generating function of the Hermite polynomials is an exponential function, the Hermite coefficients of a ridge function are calculated from one-dimensional Hermite coefficients easily, as the following lemma shows. Dimensions with $a_j=0$ only admit $n_j=0$ and can be removed. We therefore assume $a_j\neq0$ for all
$j\in[d]$ and that the ridge parameters are sorted, i.e.,\ $|a_1|\geq|a_2|\geq\dots\geq|a_d|>0$.
\begin{lemma}\label{lem:coeff_hermite}
Let $\mu=\frac{1}{(\sqrt{2\pi})^{d}}\e^{-\norm{\x}^2/2}$ be the standard d-dimensional Gaussian measure on $\mathbb{R}^d$ and let $H_{\bm{n}}(x) = \prod_{i=1}^d H_{n_i}(x_i)$ denote the orthonormal multivariate probabilistic Hermite polynomials.
If a function $f \in L_2(\mathbb{R}^d, \mu)$ is a ridge function, i.e., it admits the univariate expansion
\begin{equation}\label{eq:ridge_func}
f(\x) = g\left(\sum_{i=1}^d a_i x_i\right) = \sum_{n=0}^\infty \tilde{c}_n h_n(\xi), \quad \text{ with the normalization } \sum_{i=1}^d a_i^2 = 1, \text{ and } \xi = \sum_{i=1}^d a_i x_i,
\end{equation}
then its coefficients $c_{\bm{n}} = \langle f, H_{\bm{n}} \rangle_{L_2(\mu)}$ are given explicitly for any multi-index $\bm{n} \in \mathbb{N}_0^d$ with $\norm{\bm{n}}_1 = n$ by
\begin{equation}\label{eq:c_n_hermite}
c_{\bm{n}} = \tilde{c}_n \cdot \sqrt{\frac{n!}{n_1! n_2! \dots n_d!}} \cdot \prod_{i=1}^d a_{i}^{n_i}.
\end{equation}
\end{lemma}
\begin{proof}
The generating function for the one-dimensional probabilistic Hermite polynomials $H_n(t)$, which are orthonormal with respect to the standard Gaussian measure, is given by
\begin{equation*}
\e^{ t \cdot x - \frac{t^2}{2} } = \sum_{n=0}^\infty \frac{t^n}{\sqrt{n!}} H_n(x).
\end{equation*}
We now substitute $x = \sum_{i=1}^d a_i x_i$,
\begin{equation}\label{eq:proof_step1}
\exp\left( \left(\sum_{i=1}^d a_{i} x_i\right) t - \frac{t^2}{2} \right) = \sum_{n=0}^\infty \frac{t^n}{\sqrt{n!}} H_n\left(\sum_{i=1}^d a_{i} x_i\right).
\end{equation}
Because of the normalization of the coefficients $a_i$, we have
\[
\frac{t^2}{2} =  \sum_{i=1}^d \frac{(a_i t)^2}{2},
\]
such that
\begin{align*}
\exp\left( \sum_{i=1}^d x_i a_i t - \sum_{i=1}^d \frac{(a_i t)^2}{2} \right) &= \prod_{i=1}^d \exp\left( x_i a_i t - \frac{(a_it)^2}{2} \right) 
= \sum_{n=0}^\infty \frac{t^n}{\sqrt{n!}} H_n\left(\sum_{i=1}^d a_{i} x_i\right).
\end{align*}
Each individual factor in the product on the left-hand side mirrors the exact structure of the original generating function evaluated at $x = x_i$ with the scaled parameter $t_i= a_i t$. We therefore replace each exponential factor with its respective series expansion,
\begin{equation*}
\prod_{i=1}^d \left( \sum_{n_i=0}^\infty \frac{(a_i t)^{n_i}}{\sqrt{n_i!}} H_{n_i}(x_i) \right) = \sum_{n=0}^\infty \frac{t^n}{\sqrt{n!}} H_n\left(\sum_{i=1}^d a_{i} x_i\right).
\end{equation*}
To expand the left-hand side, we apply the multivariate generalization of the Cauchy product for infinite series,
\[
\sum_{\bm{n} \in \mathbb{N}_0^d} \frac{a_1^{n_1} a_2^{n_2} \dots a_d^{n_d}}{\sqrt{n_1! n_2! \dots n_d!}} t^{\norm{\bm{n}}_1} H_{n_1}(x_1) \dots H_{n_d}(x_d) = \sum_{n=0}^\infty \frac{t^n}{\sqrt{n!}} H_n\left(\sum_{i=1}^d x_i a_i \right).
\]
Since this identity must hold as a formal power series for all values of $t$, we can perform a coefficient comparison for a fixed power $t^n$. Multiplying both sides of the equation by $\sqrt{n!}$ yields the desired representation.
\end{proof}
Note that with the definition of multinomial coefficients, we have for every $n\in \N$,
\begin{equation}\label{eq:sum_n_1_norm}
    \sum_{\stackrel{\bm n\in \N_0}{ \norm{\bm n}_1=n}} |\bm c_{\bm n}|^2 = |\tilde c_{n}|^2 \sum_{\stackrel{\bm n\in \N_0 }{ \norm{\bm n}_1=n}} \binom{n}{n_1,\ldots,n_d} \prod_{i=1}^da_i^{2n_i}
    =|\tilde c_{n}|^2 \left(\sum_{i=1}^da_i^2\right)^{n} = |\tilde c_{n}|^2.
\end{equation}
This means that for all $\bm n $ with $\norm{\bm n}_1 = n$, the $d$-dimensional coefficients are bounded by the one-dimensional coefficients, $|c_{\bm n}|\leq |\tilde c_{n}|$.
Furthermore, the coefficients $c_{\bm n}$ have a product structure,
\[c_{\bm n} = \tilde c_{n}\sqrt{n!}\,\prod_{i=1}^d\frac{a_i^{n_i}}{\sqrt{n_i!}},\]
which allows us to use a modified DIS algorithm similar to Algorithm~\ref{alg:DIS} using the one-dimensional Hermite coefficients $\tilde c_{n}$. This is summarized in Algorithm~\ref{alg:DIS_ridge}.

\paragraph{Description of the algorithm.}
In Algorithm~\ref{alg:DIS_ridge}, we present a dimension-iterative search strategy to efficiently compute the best $s$-term index set $\Lambda(\eps,f)$ for ridge functions $f(\bm x)=g(\bm a^\top\bm x)$, which is a modification of Algorithm~\ref{alg:DIS} for tensor product functions. 
Exploiting the structure of the multivariate Hermite basis, the algorithm relies on the fact that the total degree $\|\bm{n}\|_1 = n$ acts as a global constraint.
The outer loop first identifies all total degrees $n \in \tilde{\Lambda}$ by thresholding the one-dimensional coefficients $\tilde{c}_n(g)$.
For each active $n$, the inner loop subsequently distributes the remaining degree $R = n - \|\bm{n}\|_1$, dimension by dimension.

\paragraph{Analysis of the algorithm.} 
We use Lemma~\ref{lem:coeff_hermite} to calculate the Hermite coefficients of a ridge function $f(\bm x)=g(\bm a^\top\bm x)$.
We assume that the ridge parameters are sorted, $|a_1|\geq|a_2|\geq\dots\geq|a_d|>0$. A partial index $(n_1,\dots,n_i)$ with remaining degree
$R=n-\sum_{\ell\leq i}n_\ell$ can only be completed to an index in $\Lambda(\varepsilon,f)$ if
\[
  \theta\cdot M_i(R)\geq\varepsilon,
  \qquad
  \theta \coloneqq |\tilde c_n|\sqrt{n!}\prod_{\ell=1}^{i}\frac{|a_\ell|^{n_\ell}}{\sqrt{n_\ell!}},
  \qquad
  M_i(R)\coloneqq\max_{\substack{\bm k\in\N_0^{d-i}\\ \norm{\bm k}_1=R}}\ \prod_{j=i+1}^{d}\frac{|a_j|^{k_j}}{\sqrt{k_j!}},
\]
with $M_{d}(0)=1$ and $M_{d}(R)=0$ for $R>0$. 
 
\begin{lemma}\label{lem:maxplus}
  For $j\in[d]$ and $k\geq1$ denote $\delta_j(k)\coloneqq\ln|a_j|-\tfrac12\ln k$ and let $N\in\N$ denote the maximal degree of the one-dimensional coefficients $\tilde c_n(g)$. Then, for every $i\in [d]$ and $R$,
  $\ln M_i(R)$ is the sum of the $R$ largest elements of the multiset
  $\{\delta_j(k)\mid j=i+1,\dots,d,\ k\geq1\}$. In particular, $R\mapsto\ln M_i(R)$ is concave, and the values
  $M_i(R)$ can be computed in $\mathcal O(dN)$ operations.
\end{lemma}
 
\begin{proof}
  For $\bm k$ with $\norm{\bm k}_1=R$ we have
  $\ln\prod_{j>i}|a_j|^{k_j}/\sqrt{k_j!} = \sum_{j>i}\sum_{l=1}^{k_j}\delta_j(l)$, which is a sum of $R$ elements
  of the multiset and hence at most the sum of its $R$ largest elements. Conversely, since $\delta_j(l)$ is
  decreasing in $l$, the $R$ largest elements can be chosen such that for every $j$ they are of the form
  $\delta_j(1),\dots,\delta_j(k_j)$, which defines a feasible $\bm k$ attaining the bound. The increments
  $\ln M_i(R)-\ln M_i(R-1)$ are the elements of the multiset in decreasing order, hence $\ln M_i$ is concave.
  Finally, the $N$ largest elements for index $i$ are obtained by merging the $N$ largest elements for $i+1$ with
  the decreasing sequence $\delta_{i+1}(1),\dots,\delta_{i+1}(N)$, which costs $\mathcal O(N)$ per index $i$.
\end{proof}
 
\begin{algorithm}[ht]
  \DontPrintSemicolon
  \SetKwInOut{Input}{Inputs}\SetKwInOut{Output}{Outputs}
  \caption{DIS for ridge functions using Hermite polynomials}\label{alg:DIS_ridge}
  \Input{tolerance $\varepsilon>0$, one-dimensional coefficients $\tilde c_n(g)$, $n=0,\dots,N$,
    sorted ridge parameters $|a_1|\geq\dots\geq|a_{d}|>0$}
  \Output{$\Lambda(\varepsilon,f)$ for $f(\bm x)=g(\bm a^\top\bm x)$}
  Precompute the values $M_i(R)$, $i=0,\dots,d$, $R=0,\dots,N$, by Lemma~\ref{lem:maxplus}\;
  $\Lambda\gets\emptyset$\;
  \For{$n=0,\dots,N$ with $|\tilde c_n|\sqrt{n!}\,M_0(n)\geq\varepsilon$}{
    $P\gets\{(\,(),\,|\tilde c_n|\sqrt{n!}\,)\}$ \tcp*{empty partial index, remaining degree $n$}
    \For{$i=1,\dots,d$}{
      $P'\gets\emptyset$\;
      \ForEach{$(\bm n,\theta)\in P$}{
        $R\gets n-\norm{\bm n}_1$\;
        $K\gets\big\{k\in\{0,\dots,R\} : \theta\,\frac{|a_i|^k}{\sqrt{k!}}\,M_i(R-k)\geq\varepsilon\big\}$
        \ForEach{$k\in K$}{
          \lIf{$k=R$}{$\Lambda\gets\Lambda\cup\{(\bm n,k,0,\dots,0)\}$}
          \lElse{$P'\gets P'\cup\{((\bm n,k),\ \theta\,|a_i|^k/\sqrt{k!})\}$}
        }
      }
      $P\gets P'$\;
      \lIf{$P=\emptyset$}{\textbf{break}}
    }
  }
  \Return $\Lambda$\;
\end{algorithm}
 
For an index $\bm n\in\N_0^d$ let $m(\bm n)\coloneqq\max\supp\bm n$ denote its last non-zero dimension, with
$m(\bm 0)\coloneqq0$, and let $d^*\coloneqq\max_{\bm n\in\Lambda(\varepsilon,f)}m(\bm n)$ be the effective
dimension of the index set.

\begin{theorem}\label{thm:ridge-cost}
  Algorithm~\ref{alg:DIS_ridge} returns the best $s$-term index set $\Lambda(\varepsilon,f)$, and every partial index created by the algorithm can be completed to an element of $\Lambda(\varepsilon,f)$. The algorithm requires
  \[
    \mathcal O\Big(dN+\ln(N)\sum_{\bm n\in\Lambda(\varepsilon,f)}\big(1+m(\bm n)\big)\Big)
  \]
  floating-point operations.
  In particular, this is $\mathcal O\big(dN+d^*S(\varepsilon)\ln N\big)$, where $S(\eps) = | \Lambda(\eps,f)|$.
   Moreover, in addition to
  the precomputed values and the output, at most $2S(\varepsilon)$
  floating-point numbers have to be stored at any time.
\end{theorem}

\begin{proof}
  The values $M_i(R)$ cost $\mathcal O(dN)$ by Lemma~\ref{lem:maxplus}, and the test for each $n$ costs
  $\mathcal O(1)$. 
  
  A partial index kept after processing dimension $i$ has a remaining degree
  $R>0$, so a completion $\bm n\in\Lambda(\varepsilon,f)$ of it satisfies $m(\bm n)>i$. Different partial indices,
  including their total degree $n$, have different completions. Hence at most
  $\#\{\bm n\in\Lambda(\varepsilon,f):m(\bm n)>i\}$ partial indices are kept after step $i$. Together with the at
  most $S(\varepsilon)$ initial partial indices, for each total degree $n$, the
  algorithm processes at most $\sum_{\bm n\in\Lambda(\varepsilon,f)}(1+m(\bm n))$ partial indices in total.\par
  For a partial index, $\ln\big(\theta|a_i|^k/\sqrt{k!}\,M_i(R-k)\big)$ is concave in $k$
  by Lemma~\ref{lem:maxplus}, so $K$ is an interval, which is found in $\mathcal O(\ln N+|K|)$ operations by
  locating the maximum with a binary search and expanding from there. Each element of $K$ is either a new partial
  index or an element of $\Lambda(\varepsilon,f)$. Summing over all partial indices yields the first bound.
  The second bound follows from $m(\bm n)\leq d^*$ and $d^*\geq1$.\par
The dimensions are processed one after another, and step $i$ only accesses
  the new $P'$ and the previous $P$. Every partial index is stored as $i$ integers, its remaining degree and one
  floating-point value. Since for $i\geq1$, $|P|$ is at most the number of indices
  in $\Lambda(\varepsilon,f)$ of total degree $n$, at most $2S(\varepsilon)$ floating-point numbers
  are stored at any time.
\end{proof}
 
\begin{remark}
  Theorem~\ref{thm:ridge-cost} is the analogue of Theorem~\ref{thm:DIS-cost}: up to the precomputation
  and a logarithmic factor, the cost is linear in the size of the output and in the effective dimension $d^*$,
  and it does not depend on the dimension $d$. In contrast to
  Algorithm~\ref{alg:DIS}, where an index is carried along in every iteration after its last non-zero entry has
  been assigned, Algorithm~\ref{alg:DIS_ridge} returns an index as soon as its total degree has been distributed,
  so that it only contributes to the first $m(\bm n)$ levels. The cost is therefore smallest if the dimensions
  that are non-zero in many indices are processed first, which motivates the ordering by decreasing $|a_j|$.
\end{remark}

\paragraph{Threshold search.}
Algorithm~\ref{alg:eps} applies also to ridge functions if the calls of Algorithm~\ref{alg:DIS} are replaced by calls of Algorithm~\ref{alg:DIS_ridge}. It only requires that $\Lambda(\varepsilon,f)$ can be computed for a given threshold and all calls share the precomputed data, i.e., the one-dimensional coefficients $\tilde c_n$ and the sorted ridge parameters. The mode of the extrapolation is chosen according to the decay of the one-dimensional coefficients $\tilde c_n$.

\paragraph{Infinitely many variables.}
Algorithm~\ref{alg:DIS_ridge} also yields the exact best $s$-term approximation for $d=\infty$. Assume that
$K_g\coloneqq\sup_{n\geq1}\sqrt n\,|\tilde c_n|<\infty$, and let $n_j\geq1$ for some $j>D$. By~\eqref{eq:c_n_hermite},
$|c_{\bm n}|^2$ is $|\tilde c_n|^2$ times a multinomial probability with $n=\|\bm n\|_1$ trials and
probabilities $a_i^2$. This probability is at most the expected number $na_j^2$ of occurrences of $j$, so that
\begin{equation}\label{eq:ridge-trunc}
  |c_{\bm n}|\leq\sqrt n\,|\tilde c_n|\,|a_j|\leq K_g|a_{D+1}|.
\end{equation}
We therefore double $D$ until $K_g|a_{D+1}|$ is smaller than the $s$-th largest coefficient supported on the
first $D$ variables. Then no variable beyond $D$ occurs in a best $s$-term index set. Since $a_{D+1}\to0$, this
happens after finitely many steps, provided that $f$ has at least $s$ non-zero coefficients.

\subsection{Error estimates for the best $s$-term approximation in finite dimensions}
Having introduced an algorithm for computing best $s$-term approximations to ridge functions, we now apply it to study convergence rates for different classes of ridge functions.
The following theorems state error decay rates for the best $s$-term approximation of ridge functions with Hermite approximation, depending on the decay of the one-dimensional coefficients $\tilde c_n$ and the ridge parameter~$\bm a$. In particular, we distinguish between algebraic and exponential decay of the coefficients $\tilde c_{n}$.

\begin{theorem}\label{thm:ridge-rates}
  Let $f(\bm x)=g(\bm a^\top\bm x)$ with $\|\bm a\|_2=1$, and let $\tilde c_n$ denote the one-dimensional Hermite
  coefficients of $g$. If $|\tilde c_n|\leq C_g(1+n)^{-\alpha}$ for some $\alpha>1/2$, then
      \begin{enumerate}
    \item[(a)] For all $s\geq2$,
      \[
        \sigma_s(f)_{L^2(\mu)} \leq \frac{C_g}{\sqrt{2\alpha-1}}\,\big(s^{1/d}-1\big)^{-(\alpha-1/2)} .
      \]
    \item[(b)]  $\sigma_s(f)_{L^2(\mu)}=\mathcal O(s^{-r})$ as $s\to\infty$ for every
      $r<\dfrac{2\alpha-1}{d+1}$.
  \end{enumerate}
\end{theorem}
\begin{proof}
(a) 
  Let $\Lambda_N = \{\bm{n} \in \mathbb{N}_0^d \mid \|\bm{n}\|_1 \le N\}$ be the set containing all multi-indices with a total degree up to $N$.
The cardinality of this set is $S_N \coloneqq |\Lambda_N| = \binom{N+d}{d}\leq (N+1)^d$, where we used $(N+j)/j\leq N+1$ for $j\geq1$. Given $s\geq2$, let
  $N_s$ be the largest $N$ such that $|\Lambda_N|\leq s$. Then $s<|\Lambda_{N_s+1}|\leq(N_s+2)^d$, i.e.,
  $N_s+1>s^{1/d}-1$. By \eqref{eq:c_n_hermite},
  \[
    \sigma_s(f)_{L^2(\mu)}^2\leq\sum_{\bm n\notin\Lambda_{N_s}}|c_{\bm n}|^2
    =\sum_{n>N_s}\ \sum_{\norm{\bm n}_1=n}|c_{\bm n}|^2=\sum_{n>N_s}|\tilde c_n|^2 .
  \]
 Then, $\sum_{n>N}(1+n)^{-2\alpha}\leq\int_N^\infty(1+x)^{-2\alpha}\,\mathrm dx
  =\frac{(N+1)^{-(2\alpha-1)}}{2\alpha-1}$, and inserting $N_s+1>s^{1/d}-1$ gives the claim.
  
\noindent
  (b)
  Define $t\coloneqq\big(\tfrac{2\alpha-1}{2}\ln(N+1)\big)^{1/2}$ and
  \[
    \Lambda\coloneqq\big\{\bm n\in\N_0^d:\ \|\bm n\|_1\leq N,\ \big|n_i-\|\bm n\|_1a_i^2\big|\leq t\sqrt{\|\bm n\|_1}
    \ \text{ for } i=1,\dots,d-1\big\}.
  \]
  For fixed $n=\|\bm n\|_1$, each of $n_1,\dots,n_{d-1}$ ranges over at most $2t\sqrt n+1$ integers and
  $n_d=n-\sum_{i<d}n_i$, hence $|\Lambda|\leq(N+1)(2t\sqrt N+1)^{d-1}=s_N$. By \eqref{eq:c_n_hermite},
  $|c_{\bm n}|^2=|\tilde c_n|^2\,P_n(\bm n)$ for $\|\bm n\|_1=n$, where  $P_n(\bm n)=\frac{n!}{n_1!\cdots n_d!}\prod_i a_i^{2n_i}$
  is the probability function of the multinomial distribution with $n$ trials and probabilities
  $a_1^2,\dots,a_d^2$. Its marginals are binomial, $N_i\sim\mathrm{Bin}(n,a_i^2)$, and Hoeffding's inequality gives
  $\mathbb P(|N_i-na_i^2|>t\sqrt n)\leq2\e^{-2t^2}=2(N+1)^{-(2\alpha-1)}$. With a union bound over
  $i=1,\dots,d-1$ and the estimate of the tail from part~(a),
  \[
    \sum_{\bm n\notin\Lambda}|c_{\bm n}|^2
    \leq\sum_{n>N}|\tilde c_n|^2+2(d-1)(N+1)^{-(2\alpha-1)}\sum_{n\leq N}|\tilde c_n|^2
    \leq\Big(\frac{C_g^2}{2\alpha-1}+2(d-1)\|f\|^2_{L^2(\mu)}\Big)(N+1)^{-(2\alpha-1)},
  \]
  since $\sum_n|\tilde c_n|^2=\|f\|^2_{L^2(\mu)}$. Finally,
  $s_N\leq C_{\alpha,d}(N+1)^{(d+1)/2}\ln(N+1)^{(d-1)/2}$ and $\sigma_s$ is non-increasing in $s$,
  which gives the rate.
 \end{proof}

This theorem identifies a global algebraic rate of order $(\alpha-1/2)/d$ holding for all $s \geq 2$, with a faster algebraic rate of order arbitrarily close to $2(\alpha-1/2)/(d+1)$ holding asymptotically for large $s$. Both rates suffer from the curse of dimensionality. In the next result, we show that dimension-independent algebraic rates can be obtained with exponential decay of the one-dimensional coefficients in combination with summability of the ridge parameter $\bm{a}$. Note that the following theorem is formulated for infinite-dimensional functions $f : \mathbb{R}^{\mathbb{N}} \rightarrow \mathbb{R}$.

 \begin{theorem}\label{thm:ridge-rates2}
 If $|\tilde c_n|\leq C_g\,e^{-\beta n}$, $\bm a\in\ell^1$, and
  $b_i\coloneqq e^{-\beta}\big(\|\bm a\|_1|a_i|\big)^{1/2}$ satisfies $b_1<1$, then for every $0<p<2$ with
  $\bm a\in\ell^{p/2}$ and all $s\in\N$
  \[
    \sigma_s(f)_{L^2(\mu)}\leq C_g\prod_{i}\big(1-b_i^p\big)^{-1/p}\,s^{-(1/p-1/2)} .
  \]
  In particular, if $\bm a\in\ell^q$ for all $q>0$, e.g., $|a_i|\lesssim 2^{-i}$, the best $s$-term error decays
  faster than any algebraic rate.
\end{theorem}
  \begin{proof}
 For any weights $w_i>0$, a single term of the multinomial expansion is bounded by the full sum,
$\frac{n!}{\bm n!}\prod_iw_i^{n_i}\leq(\sum_iw_i)^n$. With $w_i=|a_i|$, \eqref{eq:sum_n_1_norm} gives
\[
  |c_{\bm n}|^2=|\tilde c_n|^2\,\frac{n!}{\bm n!}\prod_i a_i^{2n_i}
  \leq|\tilde c_n|^2\,\|\bm a\|_1^{\,n}\prod_i|a_i|^{n_i}
  \leq C_g^2\prod_i b_i^{2n_i},
\]
since $n=\sum_in_i$. Hence
$\|\bm c\|_p^p\leq C_g^p\prod_i\sum_{k\geq0}b_i^{pk}=C_g^p\prod_i(1-b_i^p)^{-1}$, which is finite since
$b_i\leq b_1<1$ and $\sum_ib_i^p<\infty$ for $\bm a\in\ell^{p/2}$. Stechkin's lemma yields the claim.
\end{proof}

\subsection{Subalgebraic rates for algebraically decaying coefficients in infinite dimensions}
Theorem~\ref{thm:ridge-rates} covers algebraically decaying coefficients $\tilde c_n$, but its rates
deteriorate as $d$ grows, and Theorem~\ref{thm:ridge-rates2} requires exponentially decaying coefficients.
We now show that algebraically decaying coefficients $\tilde c_n$ combined with a decaying ridge parameter
$\bm a$ yield subalgebraic rates for functions of infinitely many variables. Once more we consider functions of countably-many variables. Since a function of $d$
variables is a special case, these rates hold uniformly in $d$. \par

The equality~\eqref{eq:c_n_hermite} also holds for $d=\infty$, i.e.,
\begin{equation}\label{eq:ridge-multinomial}
  |c_{\bm n}|^2=|\tilde c_n|^2\,P_n(\bm n),\qquad
  P_n(\bm n)\coloneqq\frac{n!}{\bm n!}\prod_{i\in \supp \bm n}a_i^{2n_i},\qquad \|\bm n\|_1=n,
\end{equation}
where $P_n$ is the probability function of the multinomial distribution $\mathcal M(n,\bm p)$ with
$p_i\coloneqq a_i^2$.

We have to introduce some notation. Let $\bm\lambda=(\lambda_i)_{i\in\N}$ with $\lambda_i>0$ and $\lambda_i\to0$ be an auxiliary weight sequence.
Denote $\F\coloneqq \{\bm n =(n_i)_{i\in \N}\mid \supp \bm n<\infty \}$. For $\bm n\in\F$ and $k\in\N$ let
\begin{equation}\label{eq:weights-W}
  \omega_{\bm\lambda}(\bm n)\coloneqq\sum_{i\in \supp \bm n}\frac{n_i}{\lambda_i},
  \qquad
  W_{k,\bm\lambda}(\bm n)\coloneqq 1+\sum_{j=1}^k j!\sum_{\substack{\bm r\in\F\\ \|\bm r\|_1=j}}\
  \prod_{i\in \bm r}\binom{n_i}{r_i}\lambda_i^{-r_i}.
\end{equation}
Since $\binom{n_i}{r_i}=0$ for $r_i>n_i$, all sums are finite. Finally, let
\[
  A_{\bm\lambda}\coloneqq\sum_i\frac{a_i^2}{\lambda_i},
  \qquad
  K_{\bm\lambda}(x)\coloneqq\#\{\bm n\in\F:\ \omega_{\bm\lambda}(\bm n)\leq x\},
  \qquad
  J_{\bm\lambda}(x)\coloneqq\#\{i\in\N:\ \lambda_i^{-1}\leq x\},
\]
for $x>0$, where $K_{\bm\lambda}(x)$ and $J_{\bm\lambda}(x)$ are finite since $\lambda_i\to0$.

\begin{theorem}\label{thm:ridge-subalg}
  Let $f(\bm x)=g(\bm a^\top\bm x)$ with $\|\bm a\|_2=1$, let $\bm\lambda$ be as above with
  $A_{\bm\lambda}<\infty$, let $k\in \N,N\geq 1$, and let
  $\Lambda_N\coloneqq\{\bm n\in\F:\ W_{k,\bm\lambda}(\bm n)\leq N^k\}$. Then
  \begin{align}
    \sigma_{|\Lambda_N|}(f)^2_{L^2(\mu)}
      &\leq\sum_{n=0}^\infty|\tilde c_n|^2\min\Big\{1,\ N^{-k}\sum_{j=0}^kj!\binom{n}{j}\,A_{\bm\lambda}^j\Big\},
      \label{eq:ridge-subalg-explicit}\\
    |\Lambda_N|&\leq K_{\bm\lambda}(kN)\,\big(1+J_{\bm\lambda}(N^k)\big)^{k-1}.
      \label{eq:ridge-subalg-size}
  \end{align}
  If, in addition, $|\tilde c_n|\leq C_g(1+n)^{-\alpha}$ for some $\alpha>1/2$ and $k>2\alpha-1$, then for
  all $s\geq K_{\bm\lambda}(kN)\,\big(1+J_{\bm\lambda}(N^k)\big)^{k-1}$, the best $s$-term approximation error is bounded by
  \begin{equation}\label{eq:ridge-subalg-rate}
    \sigma_s(f)_{L^2(\mu)}\leq C_{\alpha,k}\,C_g\,\max\{1,A_{\bm\lambda}\}^{\alpha-1/2}\,N^{-(\alpha-1/2)},
    \quad
    C_{\alpha,k}\coloneqq\Big(2+\frac{1}{k+1-2\alpha}+\frac{1}{2\alpha-1}\Big)^{1/2}.
  \end{equation}
\end{theorem}

\begin{proof}
Let $\bm n\in\N_0$ with $\norm{\bm n}_1=n$. Let
  $\zeta_1\geq\dots\geq\zeta_n$ be the numbers $\lambda_i^{-1}$, each repeated $n_i$ times. Choosing $r_i$ of the $n_i$ copies
  of $\lambda_i^{-1}$ shows that the inner sum in~\eqref{eq:weights-W} equals the elementary symmetric
  polynomial $e_j(\zeta_1,\dots,\zeta_n)$. Hence,
  \[
   W_{k,\bm\lambda}(\bm n)=1+\sum_{j=1}^kj!e_j(\zeta_1,\dots,\zeta_n) \,\quad \text{ with } e_j(\zeta_1,\dots,\zeta_n)
    =\sum_{\substack{t_1,\dots,t_j\in[n]\\ t_1< t_2< \ldots< t_j}}\zeta_{t_1}\cdots\zeta_{t_j} .
  \]
  Let $\bm n$ distributed according to the multinomial distribution with $p_i=a_i^2$. Then, 
  \[ \mathbb E_{\bm n}\left[ \zeta_{t}\right] = \sum_{i}p_i\lambda_i^{-1}=A_{\bm \lambda},\]
  such that,
  \begin{equation*}
    \mathbb E_{\bm n}\big[W_{k,\bm\lambda}(\bm n)\big] 
    =1+\sum_{j=1}^kj!\,\mathbb E_{\bm n} \left[e_j(\zeta_1,\dots,\zeta_n)\right]
    =\sum_{j=0}^kj!\binom{n}{j}\,A_{\bm\lambda}^j .
  \end{equation*}
  By~\eqref{eq:ridge-multinomial}, the definition of the index-set $\Lambda_N$ and Markov's inequality,
  \[
    \sigma_{|\Lambda_N|}(f)^2_{L^2(\mu)}\leq\sum_{\bm n\notin\Lambda_N}|c_{\bm n}|^2
    =\sum_{n=0}^\infty|\tilde c_n|^2\,\mathbb P_{\bm n}\big(W_{k,\bm\lambda}>N^k\big)
    \leq\sum_{n=0}^\infty|\tilde c_n|^2\min\Big\{1,\ N^{-k}\sum_{j=0}^kj!\binom{n}{j}\,A_{\bm\lambda}^j\Big\}.
  \]
This yields~\eqref{eq:ridge-subalg-explicit}.\\

  We have $\zeta_1<e_1<N^k$ and $\zeta_k^k\leq \zeta_1\cdots\zeta_k<e_k<N^k$, so $\zeta_k<N$.
  Let $q\coloneqq\sum_{t\geq k}\zeta_t$. If $q<(k-1)\zeta_k$, then $q<(k-1)N<kN$. Otherwise, we restrict the sum in $e_k$
  to tuples in $\{k,\dots,n\}$ and sum successively over $t_k,\dots,t_1$. The sum over $t_{\ell+1}$ omits
  $\ell\leq k-1$ terms, each at most $\zeta_k$, hence
  \[
    N^k> e_k(\zeta_1,\ldots,\zeta_k)\geq\prod_{\ell=0}^{k-1}\big(q-\ell\zeta_k\big)\geq\big(q-(k-1)\zeta_k\big)^k,
  \]
  and $q<N+(k-1)\zeta_k<kN$. In any case we have $q<kN$. 
  So, every $\bm n$ has two parts:
  \[\bm n = \underbrace{\bm n'}_{\omega_{\bm \lambda}(\bm n')=q\leq kN} + \underbrace{\bm e_{i_1}+\ldots + \bm e_{i_m}}_{m\leq k-1 \text{ big entries, } \lambda_{i_\ell}^{-1}\leq N^k},\]
  where $\bm e_i$ is the $i$-th unit vector.
  Since there are $K_{\bm\lambda}(kN)$ possibilities for $\bm n'$ and for every big entry there are at most $J_{\bm \lambda}(N^k)$ indices, we obtain~\eqref{eq:ridge-subalg-size}.\\

 For all $s\geq |\Lambda_N|$ we have that $\sigma_s(f)_{L^2(\mu)}\leq\sigma_{|\Lambda_N|}(f)_{L^2(\mu)}$. Let
  $\tau\coloneqq \frac{N}{\max\{1,A_{\bm\lambda}\}}$. Since $j!\binom{n}{j}\leq n^j$ and $\sum_{j=0}^kn^j\leq(1+n)^k$, \eqref{eq:ridge-subalg-explicit}
  yields,
  \begin{small}
  \begin{align*}
    \sigma_s(f)_{L^2(\mu)}^2&\leq C_g^2\sum_{n=0}^\infty(1+n)^{-2\alpha}\min\Big\{1,\ N^{-k}\sum_{j=0}^kn^j\,A_{\bm\lambda}^j\Big\}
    \leq C_g^2\sum_{n=0}^\infty(1+n)^{-2\alpha}\min\Big\{1,\ N^{-k}(1+n A_{\bm\lambda})^k\Big\}\\
  &\leq  C_g^2\sum_{n=0}^\infty (n+1)^{-2\alpha}\min\Big\{1,\Big(\frac{n+1}{\tau}\Big)^k\Big\}
  =C_g^2\tau^{-k}\sum_{n=1}^\infty n^{-2\alpha}\min\Big\{\tau^k,n^k\Big\}.
  \end{align*}
  \end{small}
  Since $k-2\alpha>-1$, we have
  $\tau^{-k}\sum_{n\leq\tau}n^{k-2\alpha}\leq\big(1+\frac{1}{k+1-2\alpha}\big)\tau^{1-2\alpha}$.
  Moreover, $\sum_{n>\tau}n^{-2\alpha}\leq\big(1+\frac{1}{2\alpha-1}\big)\tau^{1-2\alpha}$. Hence \eqref{eq:ridge-subalg-rate} follows.
\end{proof}
 Choosing the vector $\bm\lambda$ adapted to the decay
of $\bm a$ yields the following rates.

\begin{corollary}\label{cor:ridge-subalg}
  Let $f(\bm x)=g(\bm a^\top\bm x)$ with $\|\bm a\|_2=1$ and $|\tilde c_n|\leq C_g(1+n)^{-\alpha}$ for some
  $\alpha>1/2$, and let $\varepsilon\in(0,1)$.
  \begin{enumerate}
    \item[(a)] If $|a_i|\leq C_{\bm a}\,i^{-\theta}$ for all $i\in\N$ and some $\theta>1/2$, then
      $\sigma_s(f)_{L^2(\mu)}\lesssim(\log s)^{-(1-\varepsilon)\theta(2\alpha-1)}$.
    \item[(b)] If $|a_i|\leq C_{\bm a}\,\e^{-\theta i}$ for all $i\in\N$ and some $\theta>0$, then
      $\sigma_s(f)_{L^2(\mu)}\lesssim\exp\big(-(1-\varepsilon)(2\alpha-1)\sqrt{\theta\log s}\big)$.
  \end{enumerate}
  The implicit constants depend only on $\alpha$, $C_g$, $C_{\bm a}$, $\theta$ and $\varepsilon$. In
  particular, they do not depend on $s\geq2$, or, in the case of a function of $d$ variables, i.e., $a_i=0$ for $i>d$, on $d$.
\end{corollary}

\begin{proof}
  Let $k\coloneqq\lfloor2\alpha\rfloor>2\alpha-1$. We choose $\bm\lambda$ with $A_{\bm\lambda}<\infty$ and $T_s\to\infty$ such
  that
  \begin{equation}\label{eq:cor-ridge-s}
    \log K_{\bm\lambda}(kT_s)+(k-1)\log\big(1+J_{\bm\lambda}(T_s^k)\big)\leq\log s
  \end{equation}
  for large $s$, and apply~\eqref{eq:ridge-subalg-rate} with $N=T_s$. To bound $K_{\bm\lambda}$, let
  $\lambda(y)$, $y\geq0$, be the decreasing function with $\lambda(i)=\lambda_i$. Since
  $\e^{t(x-\omega_{\bm\lambda}(\bm n))}\geq1$ for $\omega_{\bm\lambda}(\bm n)\leq x$, and since
  $y\mapsto-\log(1-\e^{-t/\lambda(y)})$ is decreasing, we have for all $t,x>0$
  \begin{equation}\label{eq:cor-ridge-K}
    \log K_{\bm\lambda}(x)\leq tx+\sum_{i\geq1}-\log\big(1-\e^{-t/\lambda_i}\big)
    \leq tx+\int_0^\infty-\log\big(1-\e^{-t/\lambda(y)}\big)\d y .
  \end{equation}

  (a) Let $\lambda_i=i^{-(2\theta-1)(1-\varepsilon)}$. Then
  $A_{\bm\lambda}\leq C_{\bm a}^2\sum_ii^{-1-(2\theta-1)\varepsilon}<\infty$ and
  $J_{\bm\lambda}(x^k)\leq x^{k/((2\theta-1)(1-\varepsilon))}$. The substitution
  $u=t^{1/((2\theta-1)(1-\varepsilon))}\,y$ and the choice
  $t=x^{-(2\theta-1)(1-\varepsilon)/(1+(2\theta-1)(1-\varepsilon))}$ in~\eqref{eq:cor-ridge-K} give
  \[
    \log K_{\bm\lambda}(x)\leq C\,x^{1/(1+(2\theta-1)(1-\varepsilon))},
    \qquad C\coloneqq1+\int_0^\infty-\log\big(1-\e^{-u^{(2\theta-1)(1-\varepsilon)}}\big)\d u<\infty .
  \]
  For $T_s\coloneqq k^{-1}\big(\log s/(2C)\big)^{1+(2\theta-1)(1-\varepsilon)}$, the first term
  in~\eqref{eq:cor-ridge-s} is at most $\frac12\log s$ and the second one is $\mathcal O(\log\log s)$,
  so~\eqref{eq:cor-ridge-s} holds for large $s$. Then,
  \eqref{eq:ridge-subalg-rate} yields
  \[
    \sigma_s(f)_{L^2(\mu)}\lesssim T_s^{-(\alpha-1/2)}
    \lesssim(\log s)^{-(\alpha-1/2)(1+(2\theta-1)(1-\varepsilon))}
    \leq(\log s)^{-(1-\varepsilon)\theta(2\alpha-1)}.
  \]

  (b) Let $\lambda_i=\e^{-2\theta(1-\varepsilon)^2i}$. Then
  $A_{\bm\lambda}\leq C_{\bm a}^2\sum_i\e^{-2\theta(1-(1-\varepsilon)^2)i}<\infty$ and
  $J_{\bm\lambda}(x^k)\leq k\log x/(2\theta(1-\varepsilon)^2)$ for $x\geq1$. The substitution
  $v=t\e^{2\theta(1-\varepsilon)^2y}$, the bound $-\log(1-\e^{-v})\leq-\log v+v$, and the choice $t=1/x$
  in~\eqref{eq:cor-ridge-K} give, for $x\geq1$,
  \[
    \log K_{\bm\lambda}(x)\leq\frac{(\log x)^2}{4\theta(1-\varepsilon)^2}+C,
    \qquad C\coloneqq1+\frac{1+\int_1^\infty-\log(1-\e^{-v})\d v}{2\theta(1-\varepsilon)^2}<\infty .
  \]
  For $\log(kT_s)\coloneqq2(1-\varepsilon)\sqrt{\theta\,(\log s-2k\log\log s)}$, the first term
  in~\eqref{eq:cor-ridge-s} is at most $\log s-2k\log\log s+C$, and, since
  $\log T_s\leq2(1-\varepsilon)\sqrt{\theta\log s}$, the second one is at most $k\log\log s$ for large $s$.
  Hence~\eqref{eq:cor-ridge-s} holds for large $s$. Using $\sqrt{a-b}\geq\sqrt a-b/\sqrt a$ for
  $0\leq b\leq a$, \eqref{eq:ridge-subalg-rate} yields
  \[
    \sigma_s(f)_{L^2(\mu)}\lesssim T_s^{-(\alpha-1/2)}
    \lesssim\exp\Big(-(1-\varepsilon)(2\alpha-1)\sqrt{\theta\log s}
    +(1-\varepsilon)(2\alpha-1)\sqrt\theta\,\frac{2k\log\log s}{\sqrt{\log s}}\Big),
  \]
  and the second term in the exponent is bounded.
\end{proof}

\subsection{Numerics with Hermite polynomials}\label{sec:numerics_hermite}

We now present a series of numerical experiments, using the DIS algorithm to compute the best $s$-term approximation error for several ridge functions, comparing the convergence rates against those predicted by the previous results and, in particular, examining the transition in convergence behaviour as the dimension $d$ increases.

\subsubsection{Calculation of Hermite coefficients via the Hermite transform}\label{sec:hermite_alg_2}

Like with the original DIS algorithm, our approach relies on precomputation of the Hermite coefficients of a univariate function. We describe here an efficient procedure for computing the Hermite coefficients of a one-dimensional function $f \colon \mathbb{R} \rightarrow \mathbb{R}$ that is stable for a large maximal polynomial degree $m$.\par

In \cite{WeMa26} an efficient and stable algorithm is proposed for the Hermite transformation. Using this and a simple variable substitution, we can calculate the one-dimensional Hermite coefficients.
Hermite functions are defined as follows
\[\psi_n(x)=  \pi^{-1/4} \e^{-x^2/2} H_n\left(\sqrt{2} x\right),\]
with the probabilistic Hermite polynomials defined in~\eqref{eq:def_Hn}. The Hermite functions $\{\psi_n\}_{n\in \N_0}$ form an orthonormal basis of $L_2(\R)$. 
The approximation in terms of the Hermite function basis reads
\begin{equation}\label{eq:sum_Hermite_func} 
f(x) \approx f_m(x) = \sum_{n=0}^{m-1} a_n \psi_{n}(x).
\end{equation}
Let $\X_{\text{quad}} = \{x_0,\ldots, x_{m-1}\}$ be the Gauss-Hermite quadrature nodes of degree $m$, i.e., the roots of $\psi_m$. 
In contrast to the orthogonal projection on the finite-dimensional span of $\{\psi_0,\ldots,\psi_{m-1}\}$ here the function $f_m$ interpolates $f$ at the quadrature nodes. In~\cite{WeMa26} the authors propose a method for calculating the coefficients $a_n$ in~\eqref{eq:sum_Hermite_func} given the vector of values at the quadrature points $\X_{\text{quad}}$. A change of variable then reveals
\begin{align*}
a_n &\approx \int_\R f(x) \psi_n(x) \d x = \pi^{-1/4} \int_\R f(x) \e^{-x^2/2} H_n\left(\sqrt{2} x\right)\d x
=  \frac{1}{\sqrt{2}}\pi^{-1/4} \int_\R f\left(\frac{x}{\sqrt{2}}\right) \e^{-x^2/4} H_n\left(x\right)\d x\\
&=  \pi^{1/4} \int_\R f\left(\frac{x}{\sqrt{2}}\right)\e^{x^2/4} \frac{\e^{-x^2/2}}{\sqrt{2\pi}} H_n\left(x\right)\d x
=  \pi^{1/4} c_n\left(f\left(\frac{x}{\sqrt{2}}\right)\e^{x^2/4}\right).
\end{align*}
This means the Hermite coefficients of a function $f$ are approximated by
\[c_n(f) \approx  \pi^{-1/4}  a_n( \e^{-x^2/2} f(\sqrt{2} x)).\]
Therefore, the algorithm from~\cite{WeMa26} can also be used to calculate the one-dimensional Hermite coefficients effectively.

\subsubsection{Numerics for ridge functions with Hermite polynomials}
We study the following test functions:
\begin{align*}
f_3 &\colon \R^d \rightarrow \R, & f_3(\bm x) &= g\left(\sum_{i=1}^d a_ix_i\right), \quad g(x) =  \e^{-0.05 x^2},\\
f_4 &\colon \R^d \rightarrow \R, & f_4(\bm x) &= g\left(\sum_{i=1}^d a_ix_i\right), \quad g(x) =  |x|^3,
\end{align*}
with the directions $a_i\sim2^{-i}$ and $a_i\sim i^{-2}$, normalized such
that $\|\bm a\|_2=1$. We apply Algorithm~\ref{alg:DIS_ridge} to both functions
and compute the one-dimensional Hermite coefficients with the method of Section~\ref{sec:hermite_alg_2}. 

\begin{figure}[t]
  \centering
  \includegraphics[width=0.66\textwidth]{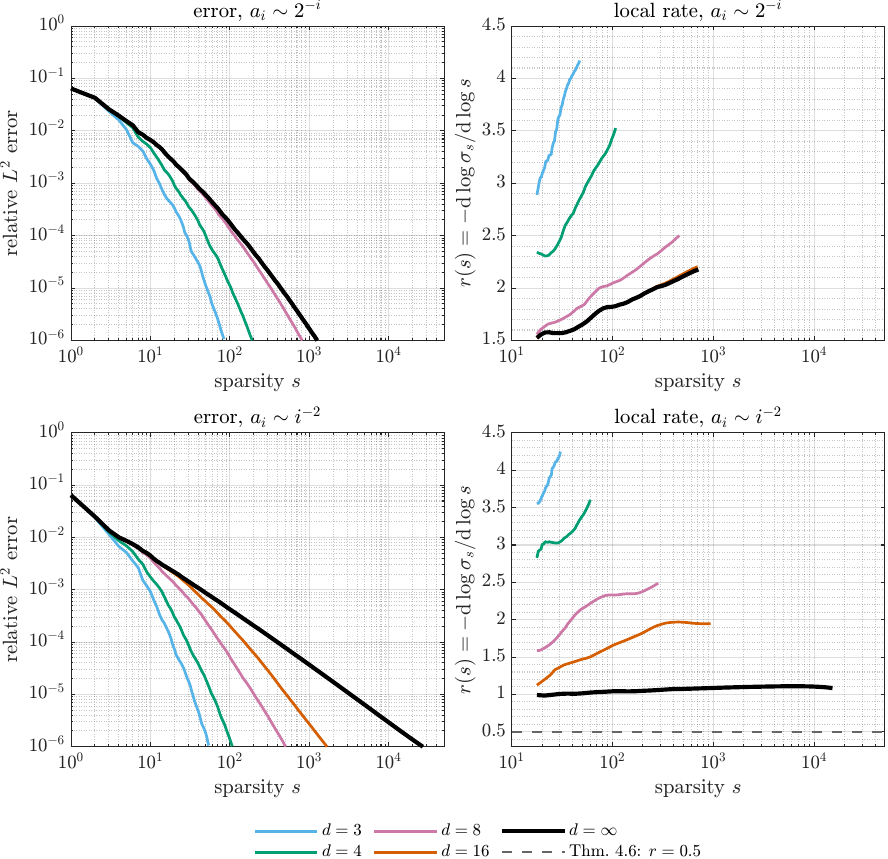}
  \caption{Relative error (left) and local rate (right) of the best $s$-term approximation of $f_3$ for
  $a_i\sim2^{-i}$ (top) and $a_i\sim i^{-2}$ (bottom) and different dimensions $d$. The dashed line is the
  rate $1/2$ guaranteed by Theorem~\ref{thm:ridge-rates2} for $a_i\sim i^{-2}$.}
  \label{fig:error_hermite_f6}
\end{figure}

\begin{figure}[htbp]

         \centering
         \includegraphics[width=0.66\textwidth]{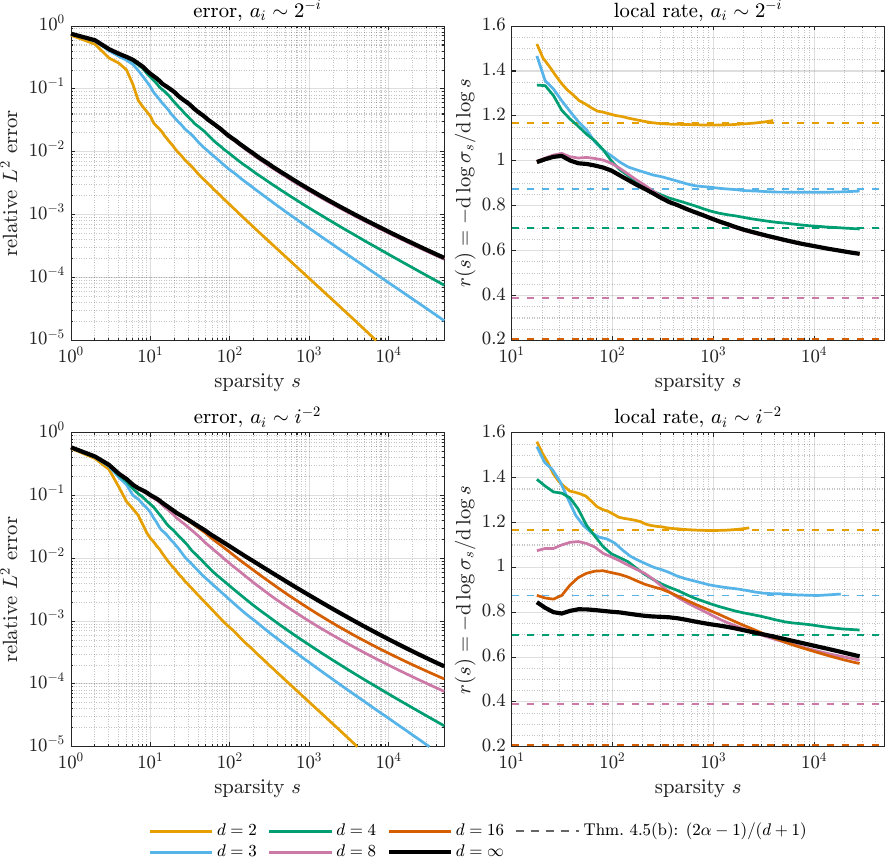}

     \caption{The error decay rates for the function $f_4$ for different dimension $d$. }
     \label{fig:error_hermite_f7}
\end{figure}

For both functions, Figures~\ref{fig:error_hermite_f6} and~\ref{fig:error_hermite_f7} show the relative error and the local rate
$r(s)=-\mathrm d\log\sigma_s/\mathrm d\log s$, computed by a least-squares fit for small dimensions $d$ and for $d=\infty$. The error is computed exactly by Parseval's identity, and the curves end where it reaches $10^{-6}$, since the subtraction $\|g\|^2-\sum_{k\le s}|c_{(k)}|^2$ is not reliable below this value in double precision. 

\paragraph{The function $f_3$.}
The Hermite coefficients of $g_3(t)=\e^{-0.05t^2}$, are
\[
  |\tilde c_{2m}|=(1.1)^{-1/2}\,\frac{\sqrt{(2m)!}}{2^m\,m!}\Big(\frac{0.1}{1.1}\Big)^m,
  \qquad \tilde c_{2m+1}=0,
\]
hence $|\tilde c_n|\leq C_g\e^{-\beta n}$ with $C_g=(1.1)^{-1/2}$ and $\beta=\tfrac12\ln (11)\approx1.20$.
For both directions, $b_1=\e^{-\beta}(\|\bm a\|_1|a_1|)^{1/2}\approx0.37<1$, so
Theorem~\ref{thm:ridge-rates2} applies uniformly in $d$.\par 

  For $a_i\sim2^{-i}$, since $\bm a\in\ell^q$ for every $q>0$,
    Theorem~\ref{thm:ridge-rates2} predicts super-algebraic decay, uniformly in $d$. Accordingly, the
    local rates in Figure~\ref{fig:error_hermite_f6} increase with $s$ for every $d$, including $d=\infty$,
    and the error reaches $10^{-6}$ already for $s\approx10^3$. The curves for $d=16$ and $d=\infty$
    coincide, since the variables $x_i$ with $i>16$ hardly contribute.\par
  For $a_i\sim i^{-2}$, we have $\bm a\in\ell^{p/2}$ if and only if $p>1$, and
    Theorem~\ref{thm:ridge-rates2} yields every algebraic rate below $1/2$, uniformly in $d$. For finite $d$
    the local rates are again increasing, while for $d=\infty$ the local rate is almost constant at about
    $1$, i.e., the decay is algebraic with a rate above the guaranteed one. In the proof of Theorem~\ref{thm:ridge-rates2},
    the bound $\frac{n!}{\bm n!}\prod_i|a_i|^{n_i}\leq\|\bm a\|_1^n$ ignores the concentration of the
    multinomial distribution, so the rate $1/2$ is not expected to be sharp.

\paragraph{The function $f_4$.}
The one-dimensional Hermite coefficients of $g_4(t)=|t|^3$ decay only algebraically,
$|\tilde c_n|\sim n^{-9/4}$, i.e., $\alpha=9/4$, so that Theorem~\ref{thm:ridge-rates2} does not apply.\par
For finite $d$, Theorem~\ref{thm:ridge-rates}(b) yields every algebraic rate below
    $\frac{2\alpha-1}{d+1}=\frac{7}{2(d+1)}$. In Figure~\ref{fig:error_hermite_f7}, the local rates for
    $d=2$ and $d=3$ approach these values, shown as dashed lines, for both directions. For larger $d$ the
    plateau is not reached for $s\leq5\cdot10^4$, and the local rates are still decreasing towards it, thus indicating that these asymptotic rates are not witnessed in practical regimes for the sparsity $s$.
    \par
For infinite dimension, Corollary~\ref{cor:ridge-subalg} guarantees the subalgebraic rates
    $(\log s)^{-(1-\varepsilon)7}$ for $a_i\sim i^{-2}$, and
    $\exp\big(-(1-\varepsilon)\tfrac72\sqrt{\theta\log s}\big)$ with $\theta=\ln2$ for $a_i\sim2^{-i}$.
    The local rates of these bounds, $7/\log s$ and $\tfrac74\sqrt{\theta/\log s}$, tend to zero
    as $s\to\infty$. Accordingly, the local rate for $d=\infty$ decreases with $s$ for both directions,
    from about $1$ at $s=10^2$ to about $0.6$ at $s=3\cdot10^4$, which indicates that the decay is
    indeed subalgebraic.

In the range $s\leq10^4$, the local rates for $d\geq8$ are close to those for $d=\infty$, i.e., the
transition from the algebraic rates of Theorem~\ref{thm:ridge-rates} to the subalgebraic rates of
Corollary~\ref{cor:ridge-subalg} takes place at moderate dimensions.

\section{Sums of separable functions }\label{sec:sums} 
The algorithms of the previous sections rely on the product structure of the coefficients. Many functions of
interest are not separable, but can be written or well approximated as a sum of a few separable functions, i.e.,
\begin{equation}\label{eq:sum}
  f(\bm x)=\sum_{r=1}^R f^{(r)}(\bm x),\qquad f^{(r)}(\bm x)=\prod_{i=1}^d f_i^{(r)}(x_i) \quad\text{or}\quad f^{(r)}(\bm x)=g^{(r)}(\bm a_r^\top\bm x).
\end{equation}
The first case comprises functions of low canonical rank \cite{BeGaMo09}. The second comprises shallow neural networks with standard Gaussian inputs $\bm x$,~\cite{Pi99,GeLeMa18}.
The coefficients
$c_{\bm n}(f)=\sum_{r=1}^Rc_{\bm n}(f^{(r)})$ no longer factorize, and coefficients of different terms may cancel.
Nevertheless, the index set of $f$ can be computed exactly from the index sets of the individual terms.
 
\begin{lemma}\label{lem:union}
  Let $f$ be given by \eqref{eq:sum}, and let $\varepsilon_1,\dots,\varepsilon_R>0$ with
  $\sum_{r=1}^R\varepsilon_j=\varepsilon$. Then
  \[
    \Lambda(\varepsilon,f)\subseteq U\coloneqq\bigcup_{r=1}^R\Lambda(\varepsilon_r,f^{(r)}) .
  \]
\end{lemma}
 
\begin{proof}
  If $\bm n\notin U$, then $|c_{\bm n}(f^{(r)})|<\varepsilon_r$ for all $r$, and hence
  $|c_{\bm n}(f)|\leq\sum_{r=1}^R|c_{\bm n}(f^{(r)})|<\varepsilon$.
\end{proof}
 To compute the best $s$-term approximation of a function of the form~\eqref{eq:sum}, we compute the index sets of the individual terms with Algorithm~\ref{alg:DIS}, evaluate the exact coefficients of $f$ on their union, and discard all indices below the threshold. The result is exact, also in the presence of cancellation, which only affects the
efficiency through the size of the candidate set $U$. We summarize the procedure in Algorithm~\ref{alg:DIS_sum}. 
The
precomputation in Algorithm~\ref{alg:DIS_pre} is used once for every term $f^{(r)}$ and
provides, in addition to the rescaled one-dimensional coefficients, the scaling factor
$P_r=\prod_{i=1}^dc^{(r)}_{\max,i}$. For a rescaled threshold $\tilde\varepsilon\in(0,1]$, Algorithm~\ref{alg:DIS} is then
applied to every term separately. Similarly, this can be done for ridge functions with Algorithm~\ref{alg:DIS_ridge}.

\begin{algorithm}[t]
  \DontPrintSemicolon
  \SetKwInOut{Input}{Inputs}\SetKwInOut{Output}{Output}
  \caption{DIS for sums of separable or ridge functions}\label{alg:DIS_sum}
  \Input{rescaled threshold $\tilde\varepsilon\in(0,1]$, for every term $f^{(r)}$, $r=1,\dots,R$,
    the output of precomputation Algorithm~\ref{alg:DIS_pre} and $P_r=\prod_{i=1}^dc^{(r)}_{\max,i}$}
  \Output{$\Lambda(\varepsilon,f)$ for $\varepsilon=\tilde\varepsilon\sum_{r=1}^RP_r$, and the
    coefficients $c_{\bm n}(f)$, $\bm n\in\Lambda(\varepsilon,f)$}
  \For{$r=1,\dots,R$}{compute $\Lambda^{(r)}=\Lambda(\tilde\varepsilon P_r,f^{(r)})$ with
    Algorithm~\ref{alg:DIS} for separable functions or Algorithm~\ref{alg:DIS_ridge} for ridge functions.}
  $U\gets\bigcup_{r=1}^R\Lambda^{(r)}$\;
  \For{$\bm n\in U$}{$c_{\bm n}(f)\gets\sum_{r=1}^R\prod_{i=1}^dc_{n_i}(f^{(r)}_i)$}
  \Return $\{\bm n\in U:|c_{\bm n}(f)|\ge\tilde\varepsilon\sum_{r=1}^RP_r\}$\;
\end{algorithm}

\paragraph{The size of the candidate set}
The efficiency of Algorithm~\ref{alg:DIS_sum} is determined by the ratio $|U|/S(\varepsilon,f)$
between the size of the candidate set and the size of the output. This
ratio exceeds one for two reasons:

\paragraph*{(i) Cancellation.} No bound of $|U|$ in terms of $S(\varepsilon)$ can hold in general. For
$f^{(2)}=-f^{(1)}+h$ with a small separable $h$, the set $\Lambda(\varepsilon,f)=\Lambda(\varepsilon,h)$ may be empty
while $U$ is arbitrarily large. This is not a defect of the algorithm but of the representation \eqref{eq:sum}. An
index set can only be found cheaply from the terms if the terms do not cancel to leading order.

\paragraph*{(ii) Splitting the threshold.} Suppose that there is no cancellation, in the sense that
$S(\varepsilon)\ge c\max_rS_r(\varepsilon)$. If the terms have algebraically decaying coefficients,
$S_r(\varepsilon)\le C\varepsilon^{-1/\alpha}$, then with $\varepsilon_r=\varepsilon/R$
\[
  |U|\le R\,C(\varepsilon/R)^{-1/\alpha}=R^{1+1/\alpha}\,C\varepsilon^{-1/\alpha},
\]
so the ratio $|U|/S(\varepsilon,f)$ grows like $R^{1+1/\alpha}$. The method is efficient for small $R$.\par
For exponentially decaying coefficients, $S_r(\varepsilon)\approx\ln(1/\varepsilon)^{d^*}/(d^*!\prod_i\alpha_i)$, replacing $\varepsilon$ by $\varepsilon/R$ multiplies $S_r$ only by
$\big(1+\ln R/\ln(1/\varepsilon)\big)^{d^*}$, and the ratio $|U|/S(\varepsilon,f)$ equals $R\big(1+\ln R/\ln(1/\varepsilon)\big)^{d^*}$ of the union. These bounds are worst case estimates, since they count the indices of different terms separately. In
practice the sets $\Lambda(\varepsilon_r,f^{(r)})$ overlap considerably, in particular for small total
degrees, and the ratio $|U|/S(\varepsilon,f)$ is much smaller, see Table~\ref{tab:sums}.

\paragraph{Numerical example.}
We apply Algorithm~\ref{alg:DIS_sum} to sums of ridge functions
\[f(\bm x)=\sum_{r=1}^R w_r\,g_3(\bm a_r^\top\bm x)\]
in $d=8$ dimensions with $\varepsilon=10^{-8}$, using
Algorithm~\ref{alg:DIS_ridge} for the terms and $\varepsilon_r=\varepsilon|w_r|/\sum_j|w_j|$ in
Lemma~\ref{lem:union}. We consider $R$ random unit directions $\bm a_r$ with weights $w_r=1/R$, and
the difference $g_3(\bm a_1^\top\bm x)-g_3(\bm a_2^\top\bm x)$ of two ridge functions whose directions
enclose the angle $\varphi$.
In all cases, Algorithm~\ref{alg:DIS_sum} returns exactly the index set $\Lambda(\varepsilon,f)$.
Table~\ref{tab:sums} shows that without cancellation the fraction $|U|/S(\varepsilon,f)$ grows only
moderately with $R$. In the cancellation setting, the coefficients of the two terms cancel increasingly as $\varphi\to0$, and the
ratio $|U|/S(\varepsilon,f)$ grows, in accordance with~(i).\\
\begin{table}
\centering
\begin{tabular}{llrrr}
\toprule
 & & $|U|$ & $S(\varepsilon,f)$ & $|U|/S(\varepsilon,f)$ \\
\midrule
 random directions & $R=1$ & 12525 & 12525 & 1.00 \\
 & $R=2$ & 15218 & 11817 & 1.29 \\
 & $R=4$ & 17481 & 10385 & 1.68 \\
 & $R=8$ & 21704 & 9578 & 2.27 \\
\midrule
 cancellation & $\varphi=1$ & 14065 & 10795 & 1.30 \\
 & $\varphi=0.1$ & 7772 & 4125 & 1.88 \\
 & $\varphi=0.01$ & 6994 & 1667 & 4.20 \\
\bottomrule
\end{tabular}
\caption{Size of the candidate set $U$ and factor $|U|/S(\varepsilon,f)$ of Algorithm~\ref{alg:DIS_sum}
  for sums of ridge functions, $d=8$, $\varepsilon=10^{-8}$. Either $R$ random directions,
  or the difference of two ridge functions with directions at angle $\varphi$ (cancellation). In all cases the computed index set coincides with $\Lambda(\varepsilon,f)$. }
\label{tab:sums}
\end{table}

\section{Summary and Outlook}
We have presented the DIS algorithm that computes the exact best $s$-term approximation of functions with structured polynomial coefficients, namely separable functions, ridge functions and sums of a few such functions. The algorithms only require the one-dimensional coefficients and construct the set of all coefficients above a threshold $\eps$. For separable functions, the cost is bounded by $4d^*S(\varepsilon)+1$ operations. Together with a calibration of the threshold $\eps$ for a prescribed sparsity $s$ and with conditions under which a finite-dimensional truncation yields the exact index set this allows us to compute best $s$-term errors in high and even infinite dimensions. These exact errors serve as a benchmark for examining theoretical error rates against the practical performance of numerical methods. In particular -- and as we have done in several instances in the paper -- they allow one to examine when and if asymptotic rates in $s \rightarrow \infty$ are witnessed in practical ranges and, in scenarios where there are several different rates available (e.g., a finite-dimensional rate and an infinite-dimensional rate) which rate is seen in practice as both $d$ increases.

A natural next step is to extend this work from functions to the approximation of operators between Hilbert spaces. Expanded in its Karhunen--Lo\`eve basis an operator becomes a function of countably many variables, meaning it can be represented as an expansion in an orthonormal basis with Hilbert- as opposed to scalar-valued coefficients \cite{AdGrMa24}. The ensuing best $s$-term approximation can be used to characterize the $m$-widths of various classes of operators \cite{AdGrMa26}, providing insight into the best possible performance of any operator learning algorithm.
Extending the algorithms of this paper to this setting requires coefficients with values in the output Hilbert space of the operator. Doing so would allow one to examine asymptotic theoretical rates for operator learning and to compare common operator learning methods, e.g., those using neural operators, against benchmark rates for various operator classes.

\subsection*{Acknowledgments}
BA acknowledges support from the Natural Sciences and Engineering Research Council of Canada (NSERC) through grants RGPIN-2026-04531 and DGDND-2026-04531. SB acknowledges support from NSERC through grant RGPIN-2020-06766. BA \& SB acknowledge the
support of FRQ (Fonds de recherche du Qu\'ebec) -- Nature et Technologies through grant 359708. LW acknowledges support from the German Research Foundation (DFG) under project number 569580074.

\subsection*{Use of generative AI}
During the preparation of this work, the authors used LLMs by Anthropic (Claude Opus 5.5.) to assist with language
editing, drafting parts of the text and  refining code for numerical experiments. All results were verified by the authors, who reviewed and edited the content as needed and take full responsibility for the content of the article.

\bibliographystyle{abbrvurl}
\bibliography{references}

\end{document}